\documentclass[12pt]{amsart}
\usepackage[utf8]{inputenc}
\usepackage{amsmath,amssymb,amsthm}
\usepackage{enumerate, euler, palatino}
\usepackage[colorlinks=true]{hyperref}
\hypersetup{urlcolor=blue, citecolor=red , linkcolor= blue}
\usepackage{cite}
\usepackage[a4paper,margin=2.5cm]{geometry}

\theoremstyle{plain}
\newtheorem{theorem}{Theorem}[section]
\newtheorem{proposition}[theorem]{Proposition}
\newtheorem{lemma}[theorem]{Lemma}
\newtheorem{corollary}[theorem]{Corollary}

\theoremstyle{definition}

\newtheorem{example}[theorem]{Example}
\newtheorem{remark}[theorem]{Remark}

\begin{document}
	
	\title[Operator monotone functions and the near order]{Operator monotone functions, the near order, and extensions of the Fong--Tsui theorem}
	
	\author{Hranislav Stankovi\'c}
	\address{Faculty of Electronic Engineering, University of Ni\v{s}, Aleksandra Medvedeva 4, 18000 Ni\v{s}, Serbia}
	\email{hranislav.stankovic@elfak.ni.ac.rs}
	
	\subjclass[2020]{Primary 47A63; Secondary 47A64, 47B15}
	\keywords{Operator monotone function; near order; geometric mean; Furuta inequality; Fong--Tsui conjecture}
	
	\begin{abstract}
		Let $f$ be a non-constant continuous operator monotone function on $[0,\infty)$ and let $X,Y$ be positive operators with $f(X)\le f(Y)$. We prove that $|X^sY^s|\le Y^{2s}$ for every $s\ge1/2$, and that this range is optimal among positive exponents. In particular, if $Y$ is invertible, then $X\#Y^{-1}\le I$, that is, $X$ is below $Y$ in the near order of Dumitru and Franco. We further prove that $f(|T|)\le f(|\operatorname{Re}T|)$ forces a bounded operator $T$ to be self-adjoint whenever $f$ is a non-constant operator monotone function on an open interval containing the spectra of both moduli. For $f(t)=t$ this is the recently proved Fong--Tsui theorem. If $\operatorname{Re}T$ is invertible, self-adjointness already follows from $|T|\#|\operatorname{Re}T|^{-1}\le I$, and the condition remains sufficient with a Kubo--Ando mean $\sigma$ in place of the geometric mean if and only if $\sigma\ge\#$. The geometric mean is the only such mean for which the condition is also necessary for self-adjointness.
	\end{abstract}
	
	\maketitle
	
	\bigskip
	
	\section{Introduction}\label{sec:intro}
	
	\bigskip
	
	Let $\mathcal{H}$ be a complex Hilbert space and let
	$\mathfrak{B}(\mathcal{H})$ be the algebra of bounded
	linear operators on $\mathcal{H}$. An operator is positive
	if it is self-adjoint with non-negative spectrum.
	For self-adjoint operators $X$ and $Y$, we write
	$X\le Y$ if $Y-X$ is positive (the L\"owner order).
	The inner product on $\mathcal{H}$ is taken to be linear in the first variable. We denote the identity operator by $I$. For $T\in\mathfrak{B}(\mathcal{H})$, let $T^*$, $\sigma(T)$ and $r(T)$ denote its adjoint, spectrum and spectral radius, respectively. We write
	\[
	|T|=(T^*T)^{1/2},\qquad \operatorname{Re}T=\frac{T+T^*}{2},\qquad \operatorname{Im}T=\frac{T-T^*}{2i},
	\]
	and $[X,Y]=XY-YX$.
	
	Among the relations considered below, the L\"owner order is the strongest of a hierarchy of order relations between positive operators. If $X\le Y$, then $f(X)\le f(Y)$ for every operator monotone function $f$ on $[0,\infty)$. In particular, $X^{p}\le Y^{p}$ for $0<p\le1$ by the L\"owner--Heinz theorem, while the converse fails for $p<1$. The chaotic order $\log X\le\log Y$ between positive invertible operators follows from each of the power inequalities. It was characterized by Ando \cite{Ando} and by Fujii, Furuta and Kamei \cite{FFK} through inequalities of the type discovered by Furuta \cite{Furuta}. Uchiyama \cite{Uchiyama} organized implications of this
	kind into a majorization relation between functions:
	given continuous functions $h$ and $f$ on an interval $J$,
	with $h$ non-decreasing and $f$ strictly increasing, we say
	that $h$ is majorized by $f$ if $h\circ f^{-1}$ is
	operator monotone on $f(J)$.
	Equivalently, $f(X)\le f(Y)$ implies $h(X)\le h(Y)$
	for all self-adjoint operators $X,Y$ with spectra in $J$. Recently Dumitru and Franco \cite{DF} introduced the near order on the positive definite cone, $X\preceq Y$ if and only if $X\#Y^{-1}\le I$, where $\#$ denotes the geometric mean of Kubo and Ando \cite{KA}. By the operator monotonicity of the logarithm and by Ando's theorem,
	\begin{equation}\label{eq:chain-intro}
		X\le Y\quad\Longrightarrow\quad\log X\le\log Y\quad\Longrightarrow\quad X\preceq Y,
	\end{equation}
	and neither implication can be reversed in general, even for $2\times2$ matrices (see Remark \ref{rem:range} and Corollary \ref{cor:sharp} below). For these relations on the positive definite cone of a $C^*$-algebra we refer to Li, Moln\'ar and Yang \cite{LMY}.
	
	\bigskip
	
	Our first main result (Theorem \ref{thm:monotone}) states that if $f$ is a non-constant continuous operator monotone function on $[0,\infty)$ and $X,Y$ are positive operators with $f(X)\le f(Y)$, then
	\begin{equation}\label{eq:main-intro}
		\bigl(Y^{s}X^{2s}Y^{s}\bigr)^{1/2}\le Y^{2s},\qquad\text{that is,}\qquad |X^{s}Y^{s}|\le Y^{2s},\qquad\text{for every }s\ge\tfrac12 .
	\end{equation}
	If $Y$ is invertible, the case $s=1/2$ yields the near order $X\preceq Y$. The range is optimal among positive exponents, even for $2\times2$ matrices (Corollary \ref{cor:sharp-s}). In contrast to the near order, the chaotic order need not follow from $f(X)\le f(Y)$ (Example \ref{ex:log1p}). The proof relies on Lemma \ref{lem:key}, which combines the Jensen inequality of Hansen and Pedersen \cite{HP,HP2003} with a spectral radius argument.
	
	We also establish the optimal universal range $\rho\ge1$ for the inequalities $|XY^{\rho}|\le Y^{1+\rho}$ under the same hypothesis (Corollary \ref{cor:universal-rho}). For powers and logarithms, the corresponding sharp bounds follow from the results of Tanahashi \cite{Tan} and Yanagida \cite{Yanagida}.
	
	\bigskip
	
	In 1981 Fong and Tsui asked whether $|T|\le|\operatorname{Re}T|$ forces $T$ to be self-adjoint, and proved this for matrices, compact operators and elements of finite von Neumann algebras \cite{FT}. Related self-adjointness criteria were studied in \cite{FI,FT,Kittaneh}. After partial results by Mortad \cite{Mortad}, Mbekhta and Suciu \cite{MS} and the author \cite{St2025}, the conjecture was settled in full generality by Aouichaoui, Kittaneh and Ma \cite{AKM} in September 2026.
	
	A further motivation comes from the author's earlier paper \cite{St2024}, where the implications $|T|^p\le|\operatorname{Re}T|^p\Rightarrow T=T^*$ for $p>0$ and $\log|T|\le\log|\operatorname{Re}T|\Rightarrow T=T^*$ (with the relevant invertibility assumptions) were established in finite dimensions, and their extension to arbitrary Hilbert spaces was posed as a problem. A related question in \cite{St2024} concerned the implication $f(|T|)\le f(|\operatorname{Re}T|)\Rightarrow T=T^*$ for an operator monotone function $f$ on an interval containing the spectra of both moduli. While that question was stated in finite dimensions, our second main result (Theorem \ref{thm:interval}) establishes the implication on arbitrary Hilbert spaces for every non-constant operator monotone function on an open interval containing the spectra of both moduli. This also answers the questions concerning powers and logarithms. For bounded intervals, the direct implication from $f(X)\le f(Y)$ to the near order may fail for arbitrary positive pairs (Remark \ref{rem:bounded-domain}). We overcome this difficulty by a M\"obius change of variables and a rigidity argument.
	
	We further obtain a weighted version of the Fong--Tsui theorem (Theorem \ref{thm:weighted}) and show that the near-order condition between $|T|$ and $|\operatorname{Re}T|$, together with the natural kernel inclusion $\ker(\operatorname{Re}T)\subseteq\ker T$, suffices for self-adjointness (Theorem \ref{thm:near}). In particular, when $\operatorname{Re}T$ is invertible, each of the conditions (with $|T|$ also invertible when a logarithm is used)
	\begin{equation}\label{eq:FT-chain}
		\begin{gathered}
			|T|\le|\operatorname{Re}T|,\qquad |T|^{p}\le|\operatorname{Re}T|^{p}\quad(0<p<1),\\
			\log|T|\le\log|\operatorname{Re}T|,\qquad |T|\#|\operatorname{Re}T|^{-1}\le I,
		\end{gathered}
	\end{equation}
	is equivalent to $T=T^*$ (Corollaries \ref{cor:power-log} and \ref{cor:char}). We also characterize the Kubo--Ando means for which the last inequality remains sufficient for self-adjointness and show that the geometric mean is the only one for which it is also necessary. In finite dimensions and in von Neumann algebras with a faithful normal finite trace, every strictly increasing function suffices in the functional self-adjointness criterion.
	
	\bigskip
	
	The paper is organized as follows. Section \ref{sec:prelim} collects the necessary preliminaries. Section \ref{sec:ineq} establishes the operator inequalities and their optimality. Section \ref{sec:FT} develops the Fong--Tsui type results, and Section \ref{sec:findim} treats finite dimensions and finite von Neumann algebras.
	
	\bigskip
	
	\section{Preliminaries}\label{sec:prelim}
	
	\bigskip
	
	For a closed subspace $\mathcal{M}$ of $\mathcal{H}$ we denote by $P_{\mathcal{M}}$ the orthogonal projection onto $\mathcal{M}$, and for $X\in\mathfrak{B}(\mathcal{H})$ we write
	\[
	X_{\mathcal{M}}=P_{\mathcal{M}}XP_{\mathcal{M}}|_{\mathcal{M}}\in\mathfrak{B}(\mathcal{M})
	\]
	for the compression of $X$ to $\mathcal{M}$. If $X\le Y$, then
	\begin{equation}\label{eq:comp-order}
		X_{\mathcal{M}}\le Y_{\mathcal{M}} .
	\end{equation}
	If $\mathcal{M}$ reduces $X$, then for every $Y\in\mathfrak{B}(\mathcal{H})$
	\begin{equation}\label{eq:comp-product}
		(XY)_{\mathcal{M}}=X_{\mathcal{M}}Y_{\mathcal{M}},\qquad (YX)_{\mathcal{M}}=Y_{\mathcal{M}}X_{\mathcal{M}},
	\end{equation}
	and if in addition $X$ is self-adjoint, then $f(X)_{\mathcal{M}}=f(X_{\mathcal{M}})$ for every bounded Borel function $f$ on $\sigma(X)$. For any closed subspace $\mathcal{M}$, if $Y$ is self-adjoint, then
	\begin{equation}\label{eq:comp-square}
		(Y^2)_{\mathcal{M}}-(Y_{\mathcal{M}})^2=\bigl(P_{\mathcal{M}}Y(I-P_{\mathcal{M}})YP_{\mathcal{M}}\bigr)|_{\mathcal{M}}\ge0 .
	\end{equation}
	For every continuous function on $\mathbb{R}$, the continuous functional calculus is continuous in the operator norm on self-adjoint operators.
	
	For a Borel set $\Delta\subseteq\mathbb{R}$, we denote by $\mathbf{1}_{\Delta}$ its characteristic function. For a self-adjoint operator $X$, the corresponding spectral projection is denoted by $\mathbf{1}_{\Delta}(X)$.
	
	Throughout, by an operator monotone function on $[0,\infty)$
	we mean a continuous function $f\colon[0,\infty)\to\mathbb{R}$
	such that $f(X)\le f(Y)$ whenever $X\le Y$ are positive
	operators on any Hilbert space, where $f(X)$ and $f(Y)$
	are defined by the continuous functional calculus.
	The continuity requirement at $0$ is part of our convention. Without it, the function $\mathbf{1}_{(0,\infty)}$ would be operator monotone in the Borel functional-calculus sense, although it is not strictly increasing. More generally, for an interval $J\subseteq\mathbb{R}$, a continuous function $f\colon J\to\mathbb{R}$ is operator monotone on $J$ if $f(X)\le f(Y)$ whenever $X\le Y$ are self-adjoint operators with spectra in $J$. 

	A continuous function $f\colon J\to\mathbb{R}$ is operator
	convex on $J$ if
	\[
		f(\lambda X+(1-\lambda)Y)
		\le \lambda f(X)+(1-\lambda)f(Y)
	\]
	for every $\lambda\in[0,1]$ and all self-adjoint operators
	$X,Y$ on any Hilbert space with spectra in $J$.
	It is operator concave on $J$ if $-f$ is operator convex
	on $J$, or equivalently if the above inequality is reversed.
	A non-constant operator monotone function on an interval is
	strictly increasing, and an operator monotone function on
	$[0,\infty)$ is operator concave, see \cite[Chapter V]{Bhatia}
	and \cite{HP}. Compositions of operator monotone functions
	are operator monotone, and by the L\"owner--Heinz theorem
	\cite[Theorem V.1.9]{Bhatia} the functions $t\mapsto t^{p}$,
	$0<p\le1$, are operator monotone.

	We shall use the Jensen inequality of Hansen and Pedersen
	\cite[Theorem 2.1 and Corollary 2.3]{HP2003} in the following form. Let $J=[0,b]$ for some
	$b>0$, or $J=[0,\infty)$. If $g$ is operator concave on $J$
	with $g(0)\ge0$, $V$ is positive with $\sigma(V)\subseteq J$,
	and $C$ is a contraction, then
	\begin{equation}\label{eq:HP}
		g(C^*VC)\ge C^*g(V)C .
	\end{equation}
	Indeed, $\sigma(C^*VC)\subseteq J$, since
	$0\le C^*VC\le\|V\|C^*C\le\|V\|I$. Put
	$D=(I-C^*C)^{1/2}$, so that $C^*C+D^*D=I$.
	Applying the operator Jensen inequality to $V$ and the
	zero operator with coefficients $C$ and $D$ gives
	$g(C^*VC)\ge C^*g(V)C+g(0)D^*D\ge C^*g(V)C$.

	Finally, following Uchiyama \cite{Uchiyama}, let $f,h\colon J\to\mathbb{R}$ be continuous, with $f$ strictly increasing and $h$ non-decreasing. Then $f(X)\le f(Y)$ implies $h(X)\le h(Y)$ for all self-adjoint operators $X,Y$ with spectra in $J$ if and only if $h\circ f^{-1}$ is operator monotone on $f(J)$. Both implications follow directly from the definitions. For the implication from left to right, note that every pair $U\le V$ of self-adjoint operators with spectra in $f(J)$ is of the form $U=f(X)$, $V=f(Y)$ with $X=f^{-1}(U)$ and $Y=f^{-1}(V)$.
	
	For a positive invertible $A$ and a positive $B$ the geometric mean of Kubo and Ando \cite{KA} is
	\begin{equation}\label{eq:gm-def}
		A\#B=A^{1/2}\bigl(A^{-1/2}BA^{-1/2}\bigr)^{1/2}A^{1/2}.
	\end{equation}
	It is monotone in each argument, jointly positively homogeneous, homogeneous of degree $1/2$ in each argument separately, and symmetric. The symmetry persists for non-invertible positive arguments, by the usual extension of the mean. Moreover, $(A\#B)^{-1}=A^{-1}\#B^{-1}$ for invertible $A,B$. For a positive $X$ and a positive invertible $Y$ we use the geometric mean in the form
	\begin{equation}\label{eq:gm-form}
		X\#Y^{-1}=Y^{-1}\#X=Y^{-1/2}\bigl(Y^{1/2}XY^{1/2}\bigr)^{1/2}Y^{-1/2},
	\end{equation}
	so that
	\begin{equation}\label{eq:near-equiv}
		X\#Y^{-1}\le I\quad\Longleftrightarrow\quad\bigl(Y^{1/2}XY^{1/2}\bigr)^{1/2}\le Y\quad\Longleftrightarrow\quad|X^{1/2}Y^{1/2}|\le Y .
	\end{equation}
	Following Dumitru and Franco \cite{DF}, for positive invertible $X,Y$ we write $X\preceq Y$ when $X\#Y^{-1}\le I$, or equivalently $X^{-1}\#Y\ge I$, which is the form used in \cite{DF}. We use the notation $X\preceq Y$ also when $X$ is merely positive and $Y$ is invertible.
	More generally, for $s>0$ and positive invertible $X,Y$,
	\begin{equation}\label{eq:s-equiv}
		X^{2s}\#Y^{-2s}\le I\quad\Longleftrightarrow\quad\bigl(Y^{s}X^{2s}Y^{s}\bigr)^{1/2}\le Y^{2s}\quad\Longleftrightarrow\quad|X^{s}Y^{s}|\le Y^{2s}.
	\end{equation}
	
	The following three results from the literature will be used. The first is the Ando--Hiai inequality \cite{AH}.
	
	\begin{theorem}\label{thm:AH}
		Let $A,B\in\mathfrak{B}(\mathcal{H})$ be positive and invertible. If $A\#B\le I$, then $A^{r}\#B^{r}\le I$ for every $r\ge1$.
	\end{theorem}
	
	The second is the Furuta inequality \cite{Furuta}.
	
	\begin{theorem}\label{thm:furuta}
		Let $X,Y\in\mathfrak{B}(\mathcal{H})$ satisfy $X\ge Y\ge0$. Then
		\[
		(X^{r}Y^{\alpha}X^{r})^{1/\beta}\le X^{(\alpha+2r)/\beta}
		\]
		for all $\alpha\ge0$, $r\ge0$ and $\beta\ge1$ with $(1+2r)\beta\ge\alpha+2r$.
	\end{theorem}
	
	The third is the characterization of the chaotic order due to Ando \cite{Ando}, together with its extension by Fujii, Furuta and Kamei \cite{FFK}.
	
	\begin{theorem}\label{thm:ando}
		Let $X,Y\in\mathfrak{B}(\mathcal{H})$ be positive and invertible. The following statements are equivalent.
		\begin{enumerate}[\rm($i$)]
			\item $\log X\le\log Y$.
			\item $(Y^{p/2}X^{p}Y^{p/2})^{1/2}\le Y^{p}$ for all $p>0$.
		\end{enumerate}
		Moreover, if ($i$) holds, then $(Y^{r/2}X^{p}Y^{r/2})^{r/(p+r)}\le Y^{r}$ for all $p\ge0$ and $r>0$.
	\end{theorem}
	
	By \eqref{eq:s-equiv}, statement ($ii$) says that $|X^{s}Y^{s}|\le Y^{2s}$ for all $s>0$, and its instance $p=1$ is the near order. Together with the operator monotonicity of the logarithm, this proves \eqref{eq:chain-intro}.
	
	For Section \ref{sec:FT} we also recall that a Kubo--Ando mean $\sigma$ is determined by an operator monotone function $\phi\ge0$ on $[0,\infty)$ with $\phi(1)=1$ through
	\[
	A\sigma B=A^{1/2}\phi\bigl(A^{-1/2}BA^{-1/2}\bigr)A^{1/2}
	\]
	for positive invertible $A$ and positive $B$. For arbitrary positive $A$ and $B$, the mean $A\sigma B$ is the strong limit of $(A+\varepsilon I)\sigma(B+\varepsilon I)$ as $\varepsilon\downarrow0$. The correspondence $\sigma\mapsto\phi$ is an order isomorphism, that is, $A\sigma_1B\le A\sigma_2B$ for all positive $A,B$ if and only if $\phi_1\le\phi_2$ on $[0,\infty)$ \cite{KA}. The representing function is determined by $I\sigma(tI)=\phi(t)I$. In particular, the geometric mean corresponds to $\phi(t)=\sqrt{t}$, the weighted geometric means $\#_\alpha$, $0\le\alpha\le1$, to $\phi(t)=t^{\alpha}$, the arithmetic mean to $(1+t)/2$ and the harmonic mean to $2t/(1+t)$. We write $\sigma\ge\#$ when $\phi(t)\ge\sqrt{t}$ for all $t\ge0$.
	
	\bigskip
	
	\section{Operator monotone functions and the near order}\label{sec:ineq}
	
	\bigskip
	
	In this section we establish a connection between operator
	monotone functions and the near order and determine the
	optimal range of exponents in \eqref{eq:main-intro}.
	We begin with the following lemma, which is the key
	ingredient in the proof of our main inequality.
	
	\begin{lemma}\label{lem:key}
		Let $J=[0,b]$ for some $b>0$, or $J=[0,\infty)$,
		and let $g\colon J\to\mathbb{R}$ be continuous, strictly
		increasing and operator concave. Let
		$V,W\in\mathfrak{B}(\mathcal{H})$ be positive and invertible
		with $\sigma(V),\sigma(WVW)\subseteq J$.
		If $g(WVW)\le g(V)$, then $W\le I$.
	\end{lemma}
	
	\begin{proof}
		Replacing $g$ by $g-g(0)$ preserves the assumptions,
		so we may assume $g(0)=0$. Put $\omega=\lVert W\rVert$
		and suppose that $\omega>1$. Let $C=\omega^{-1}W$, a
		positive contraction, and $U=CVC$, a positive invertible
		operator. Then $WVW=\omega^2U$. Set $m=\min\sigma(U)$
		and $M=\max\sigma(U)$, so that $0<m\le M$. Since
		$\omega^2M=\max\sigma(WVW)\in J$ and $J$ is an interval
		containing $0$, both $[m,M]$ and $[\omega^2m,\omega^2M]$
		are contained in $J$. As $g$ is strictly increasing with
		$g(0)=0$, we have $g(u)>0$ for every positive $u\in J$.
		Moreover, $\omega^2u>u$ for $u\in[m,M]$, so the function
		$u\mapsto g(\omega^2u)/g(u)$ is continuous and
		strictly greater than $1$ on $[m,M]$. Hence
		\[
		\kappa=\min_{m\le u\le M}\frac{g(\omega^{2}u)}{g(u)}>1,
		\]
		and the functional calculus of $U$ gives $g(\omega^{2}U)\ge\kappa\,g(U)$. By \eqref{eq:HP} applied to $C$ and $V$ we have $g(U)=g(CVC)\ge Cg(V)C$. Combining with the hypothesis,
		\[
		g(V)\ge g(WVW)=g(\omega^{2}U)\ge\kappa\,g(U)\ge\kappa\,Cg(V)C=\frac{\kappa}{\omega^{2}}\,Wg(V)W .
		\]
		
		Put $R=g(V)$ and $m_V=\min\sigma(V)>0$. Since
		$m_V\in J$ and $g$ is strictly increasing with $g(0)=0$,
		we have $R=g(V)\ge g(m_V)I$ with $g(m_V)>0$.
		Thus $R$ is positive and invertible, and we have
		obtained $WRW\le\theta R$ with
		$\theta=\omega^{2}/\kappa<\omega^{2}$. Multiplying by $R^{-1/2}$ from both sides gives
		\[
		\bigl(R^{1/2}WR^{-1/2}\bigr)^{*}\bigl(R^{1/2}WR^{-1/2}\bigr)=R^{-1/2}WRWR^{-1/2}\le\theta I,
		\]
		so that $\lVert R^{1/2}WR^{-1/2}\rVert\le\sqrt{\theta}$. The operator $R^{1/2}WR^{-1/2}$ is similar to $W$, hence has the same spectral radius, and since $W$ is positive its spectral radius equals its norm. Therefore
		\[
		\omega=\lVert W\rVert=r(W)=r\bigl(R^{1/2}WR^{-1/2}\bigr)\le\lVert R^{1/2}WR^{-1/2}\rVert\le\sqrt{\theta}<\omega,
		\]
		a contradiction. Hence $\lVert W\rVert\le1$, that is, $W\le I$.
	\end{proof}

	In particular, Lemma \ref{lem:key} applies to every
	non-constant continuous operator monotone function on
	$[0,\infty)$, since every such function is strictly
	increasing and operator concave. More generally, if $g$
	and $J$ are as in the lemma and $X,Y$ are positive
	invertible operators with spectra in $J$, then
	$g(X)\le g(Y)$ implies $X\preceq Y$. Indeed, apply the
	lemma to $V=Y$ and $W=X\#Y^{-1}$, for which $WVW=X$.
	By Theorem \ref{thm:AH} and \eqref{eq:s-equiv}, this also
	yields $|X^sY^s|\le Y^{2s}$ for every $s\ge1/2$.
	Thus operator concavity together with strict scalar
	monotonicity suffices for the near-order implication on
	intervals containing zero of the above form.
	
	\begin{theorem}\label{thm:monotone}
		Let $f$ be a non-constant continuous operator monotone function on $[0,\infty)$, and let $X,Y\in\mathfrak{B}(\mathcal{H})$ be positive with $f(X)\le f(Y)$. Then
		\begin{equation}\label{eq:s-family}
			\bigl(Y^{s}X^{2s}Y^{s}\bigr)^{1/2}\le Y^{2s}\qquad\text{for every }s\ge\tfrac12 .
		\end{equation}
		In particular $(Y^{1/2}XY^{1/2})^{1/2}\le Y$ and $(YX^{2}Y)^{1/2}\le Y^{2}$, and if $Y$ is invertible, then $X\preceq Y$.
	\end{theorem}
	
	\begin{proof}
		Fix $s\ge1/2$ and put $g(t)=f(t^{1/(2s)})$ for $t\ge0$. Since $0<1/(2s)\le1$, the function $t\mapsto t^{1/(2s)}$ is operator monotone on $[0,\infty)$, hence so is $g$. Moreover, $g$ is non-constant and continuous, and therefore strictly increasing and operator concave on $[0,\infty)$.
		
		Assume first that $X$ and $Y$ are invertible, and put
		\[
		W=X^{2s}\#Y^{-2s}=Y^{-s}\bigl(Y^{s}X^{2s}Y^{s}\bigr)^{1/2}Y^{-s},
		\]
		where we used \eqref{eq:gm-form}. Then $W$ is positive and invertible, and
		\[
		WY^{2s}W=Y^{-s}\bigl(Y^{s}X^{2s}Y^{s}\bigr)^{1/2}Y^{-s}Y^{2s}Y^{-s}\bigl(Y^{s}X^{2s}Y^{s}\bigr)^{1/2}Y^{-s}=Y^{-s}\bigl(Y^{s}X^{2s}Y^{s}\bigr)Y^{-s}=X^{2s}.
		\]
		Consequently $g(WY^{2s}W)=g(X^{2s})=f(X)\le f(Y)=g(Y^{2s})$, and Lemma \ref{lem:key} with $V=Y^{2s}$ gives $W\le I$. By the formula for $W$, this is \eqref{eq:s-family}.
		
		In general, let $\delta>0$. The function $t\mapsto f(t+\delta)-f(t)$ is continuous and positive on the compact interval $[0,\lVert Y\rVert]$, so
		\[
		\eta(\delta)=\min_{0\le t\le\lVert Y\rVert}\bigl(f(t+\delta)-f(t)\bigr)>0 .
		\]
		By uniform continuity of $f$ on $[0,\lVert X\rVert+1]$ there is $\delta'\in(0,\min\{\delta,1\}]$ with 
        \[\sup_{0\le t\le\lVert X\rVert}|f(t+\delta')-f(t)|\le\eta(\delta).\]
        Then
		\[
		f(X+\delta' I)\le f(X)+\eta(\delta)I\le f(Y)+\eta(\delta)I\le f(Y+\delta I),
		\]
		and $X+\delta' I$, $Y+\delta I$ are invertible. By the first part,
		\[
		\bigl((Y+\delta I)^{s}(X+\delta' I)^{2s}(Y+\delta I)^{s}\bigr)^{1/2}\le(Y+\delta I)^{2s}.
		\]
		As $\delta\to0$ we have $\delta'\to0$, both operators converge to $X$ and $Y$ in norm, and the continuous functional calculus is norm continuous, so \eqref{eq:s-family} follows. The remaining statements are the cases $s=1/2$ and $s=1$ together with \eqref{eq:near-equiv}.
	\end{proof}

    The continuity assumption at zero excludes several
important operator monotone functions, such as
$\log t$ and $-t^{-1}$. For positive invertible
operators, this restriction can be removed.

	\begin{corollary}\label{cor:open-halfline}
		Let $f$ be a non-constant operator monotone function on $(0,\infty)$ and let $X,Y$ be positive invertible operators. If $f(X)\le f(Y)$, then \eqref{eq:s-family} holds for every $s\ge1/2$.
	\end{corollary}
	\begin{proof}
		Choose $0<\varepsilon<\min\{\|X^{-1}\|^{-1},\|Y^{-1}\|^{-1}\}$. The function $\tilde f(t)=f(t+\varepsilon)$ is continuous and operator monotone on $[0,\infty)$, and $\tilde f(X-\varepsilon I)\le\tilde f(Y-\varepsilon I)$. Apply Theorem \ref{thm:monotone} to $X-\varepsilon I$ and $Y-\varepsilon I$, and let $\varepsilon\downarrow0$.
	\end{proof}
	
	The range $s\ge1/2$ in Theorem \ref{thm:monotone} and Corollary \ref{cor:open-halfline} is optimal among positive exponents. To prove this, we use a first-order necessary condition for inequalities of the form $|X^{\alpha}Y^{\beta}|\le Y^{\alpha+\beta}$. The same condition shows that operator monotonicity on a bounded interval does not suffice in Theorem \ref{thm:monotone}, and it gives the universal threshold for the inequalities $|XY^{\rho}|\le Y^{1+\rho}$ at the end of this section. Let $J\subseteq(0,\infty)$ be an open interval and let $f$ be a function that is continuously differentiable with $f'>0$ on $J$. For $\alpha>0$ and $\beta\ge0$, define the kernel $\Lambda_{f,\alpha,\beta}$ on $J\times J$ by
	\begin{equation}\label{eq:kernel}
		\Lambda_{f,\alpha,\beta}(u,v)=\frac{(uv)^{\beta}\,\bigl(u^{2\alpha}-v^{2\alpha}\bigr)}{\bigl(u^{\alpha+\beta}+v^{\alpha+\beta}\bigr)\bigl(f(u)-f(v)\bigr)}\quad(u\neq v),\qquad
		\Lambda_{f,\alpha,\beta}(u,u)=\frac{\alpha\,u^{\alpha+\beta-1}}{f'(u)} .
	\end{equation}
	By Cauchy's mean value theorem and the continuity of $f'$, the diagonal values are the continuous extensions of the off-diagonal values. Hence $\Lambda_{f,\alpha,\beta}$ is continuous on $J\times J$.
	
	\begin{proposition}\label{prop:kernel}
		Let $J\subseteq(0,\infty)$ be an open interval, let $f$ be a real function on $J$ that is continuously differentiable with $f'>0$, and let $\alpha>0$, $\beta\ge0$ and $n\ge1$. Suppose that for all positive definite $X,Y\in M_n(\mathbb{C})$ with spectra in $J$,
		\begin{equation}\label{eq:first-order-hyp}
			f(X)\le f(Y)\quad\Longrightarrow\quad |X^{\alpha}Y^{\beta}|\le Y^{\alpha+\beta}.
		\end{equation}
		Then the matrix $\bigl[\Lambda_{f,\alpha,\beta}(y_i,y_j)\bigr]_{i,j=1}^n$ is positive semidefinite for all $y_1,\dots,y_n\in J$.
	\end{proposition}
	
	\begin{proof} 
	By continuity of $\Lambda_{f,\alpha,\beta}$ and
	closedness of the cone of positive semidefinite matrices,
	it suffices to consider pairwise distinct points
	$y_1,\dots,y_n\in J$.

	Let $Y=\operatorname{diag}(y_1,\dots,y_n)$ and let
	$H\in M_n(\mathbb{C})$ be positive semidefinite.
	The spectrum of $f(Y)$ is
	$\{f(y_1),\dots,f(y_n)\}$, a subset of the open
	interval $f(J)$. Put
	$m=\min\sigma(f(Y))$ and $M=\max\sigma(f(Y))$.
	Since $0\le H\le\|H\|I$ and $mI\le f(Y)\le MI$,
	we have
	\[
	(m-\varepsilon\|H\|)I
	\le f(Y)-\varepsilon H\le MI.
	\]
	Consequently,
	\[
	\sigma(f(Y)-\varepsilon H)
	\subseteq[m-\varepsilon\|H\|,M].
	\]
	As $f(J)$ is an open interval containing $[m,M]$,
	it follows that
	$\sigma(f(Y)-\varepsilon H)\subseteq f(J)$
	for all sufficiently small $\varepsilon>0$.
	Hence
	\[
	X_\varepsilon=f^{-1}\bigl(f(Y)-\varepsilon H\bigr)
	\]
	is a well-defined positive definite matrix with spectrum
	in $J$ and
	$f(X_\varepsilon)=f(Y)-\varepsilon H\le f(Y)$.
	Since $|X_\varepsilon^{\alpha}Y^{\beta}|$ is the
	positive square root of $Y^{\beta}X_\varepsilon^{2\alpha}Y^{\beta}$,
	the hypothesis \eqref{eq:first-order-hyp} gives
	\begin{equation}\label{eq:eps-ineq}
		\bigl(Y^{\beta}X_\varepsilon^{2\alpha}Y^{\beta}\bigr)^{1/2}
		\le Y^{\alpha+\beta}.
	\end{equation}

	We expand the left-hand side to first order in
	$\varepsilon$. The function $g=f^{-1}$ is continuously
	differentiable on $f(J)$ with $g'=1/(f'\circ g)$.
	By the Daleckii--Krein formula
	\cite[Theorem V.3.3]{Bhatia}, the matrix function $g$
	is differentiable at the diagonal matrix $f(Y)$, and
	\[
	X_\varepsilon=Y-\varepsilon E+o(\varepsilon),\qquad
	E_{ij}=\frac{y_i-y_j}{f(y_i)-f(y_j)}H_{ij}
	\quad(i\neq j),\qquad
	E_{ii}=\frac{H_{ii}}{f'(y_i)},
	\]
	where we used $g(f(y_i))=y_i$.
	Applying the same formula to the function
	$t\mapsto t^{2\alpha}$ at the diagonal matrix $Y$,
	we obtain
	\[
	X_\varepsilon^{2\alpha}
	=Y^{2\alpha}-\varepsilon G+o(\varepsilon),\qquad
	G_{ij}=\frac{y_i^{2\alpha}-y_j^{2\alpha}}{y_i-y_j}
	E_{ij}\ (i\neq j),\qquad
	G_{ii}=2\alpha y_i^{2\alpha-1}E_{ii}.
	\]
	Consequently,
	\[
	Y^{\beta}X_\varepsilon^{2\alpha}Y^{\beta}
	=Y^{2\alpha+2\beta}-\varepsilon N+o(\varepsilon),
	\qquad N_{ij}=y_i^{\beta}y_j^{\beta}G_{ij}.
	\]
	The divided differences of the square root at the
	eigenvalues of the positive definite diagonal matrix
	$Y^{2\alpha+2\beta}$ are
	\[
	\frac{\sqrt{y_i^{2\alpha+2\beta}}
	-\sqrt{y_j^{2\alpha+2\beta}}}
	{y_i^{2\alpha+2\beta}-y_j^{2\alpha+2\beta}}
	=\frac{1}{y_i^{\alpha+\beta}+y_j^{\alpha+\beta}}
	\qquad(i\neq j),
	\]
	and for $i=j$ the derivative of the square root at
	$y_i^{2\alpha+2\beta}$ is given by the same expression.
	Hence the Daleckii--Krein formula gives
	\[
	\begin{aligned}
	\bigl(Y^{\beta}X_\varepsilon^{2\alpha}
	Y^{\beta}\bigr)^{1/2}
	&=Y^{\alpha+\beta}
	-\varepsilon
	\Bigl[\frac{N_{ij}}
	{y_i^{\alpha+\beta}+y_j^{\alpha+\beta}}\Bigr]_{i,j}
	+o(\varepsilon)\\
	&=Y^{\alpha+\beta}
	-\varepsilon
	\bigl[\Lambda_{f,\alpha,\beta}(y_i,y_j)H_{ij}\bigr]_{i,j}
	+o(\varepsilon).
	\end{aligned}
	\]
	Here all remainder terms $o(\varepsilon)$ are understood
	in the operator norm. Inserting this into
	\eqref{eq:eps-ineq}, dividing by $\varepsilon$ and
	letting $\varepsilon\downarrow0$, we obtain
	\[
	\bigl[\Lambda_{f,\alpha,\beta}(y_i,y_j)H_{ij}\bigr]_{i,j}
	\ge0
	\]
	for every positive semidefinite $H$.
	Taking for $H$ the matrix all of whose entries equal $1$,
	which is positive semidefinite, we conclude that
	$\bigl[\Lambda_{f,\alpha,\beta}(y_i,y_j)\bigr]_{i,j}
	\ge0$.
\end{proof} 
	
	\begin{corollary}\label{cor:sharp-s}
		Let $0<s<1/2$.
		\begin{enumerate}[\rm($i$)]
			\item There exist positive definite $X,Y\in M_2(\mathbb{C})$ such that $X-X^{-1}\le Y-Y^{-1}$ and $|X^{s}Y^{s}|\not\le Y^{2s}$.
			\item There exists $\varepsilon>0$ such that, for the function $f_\varepsilon(t)=t-(t+\varepsilon)^{-1}$, there are positive definite $X,Y\in M_2(\mathbb{C})$ with $f_\varepsilon(X)\le f_\varepsilon(Y)$ and $|X^{s}Y^{s}|\not\le Y^{2s}$.
		\end{enumerate}
		Consequently, among positive exponents the bound $s\ge1/2$ in Corollary \ref{cor:open-halfline} is optimal even for the fixed function $f(t)=t-t^{-1}$. The same bound in Theorem \ref{thm:monotone} is optimal for the class of all non-constant continuous operator monotone functions on $[0,\infty)$.
	\end{corollary}
	
	\begin{proof}
		($i$) The function $f(t)=t-t^{-1}$ is operator monotone on $(0,\infty)$, as the sum of the operator monotone functions $t$ and $-t^{-1}$. Fix $r>1$ and put $x=\log r$. We compute the kernel \eqref{eq:kernel} with $\alpha=\beta=s$ at the points $r$ and $r^{-1}$. Since
		\[
		f(r)-f(r^{-1})=2\bigl(r-r^{-1}\bigr)=4\sinh x\qquad\text{and}\qquad f'(t)=1+t^{-2},
		\]
		we obtain
		\[
		\Lambda_{f,s,s}(r,r^{-1})=\frac{r^{2s}-r^{-2s}}{\bigl(r^{2s}+r^{-2s}\bigr)\,4\sinh x}=\frac{\tanh(2sx)}{4\sinh x}
		\]
		and
		\[
		\Lambda_{f,s,s}(r,r)\,\Lambda_{f,s,s}(r^{-1},r^{-1})=\frac{s\,r^{2s-1}}{1+r^{-2}}\cdot\frac{s\,r^{1-2s}}{1+r^{2}}=\frac{s^2}{r^{2}+2+r^{-2}}=\frac{s^2}{4\cosh^2x}.
		\]
		Hence the determinant of the matrix $\bigl[\Lambda_{f,s,s}(y_i,y_j)\bigr]_{i,j=1}^2$ with $y_1=r$ and $y_2=r^{-1}$ equals
		\begin{equation}\label{eq:det-sharp}
			\frac{s^2}{4\cosh^2x}-\frac{\tanh^2(2sx)}{16\sinh^2x}=\frac{4s^2\tanh^2x-\tanh^2(2sx)}{16\sinh^2x}.
		\end{equation}
		Since $\tanh$ is strictly concave on $[0,\infty)$ and $\tanh0=0$, and since $0<2s<1$, we have
		\[
		\tanh(2sx)=\tanh\bigl(2s\cdot x+(1-2s)\cdot0\bigr)>2s\tanh x>0 .
		\]
		Thus the determinant \eqref{eq:det-sharp} is negative, and the matrix is not positive semidefinite. Proposition \ref{prop:kernel} with $J=(0,\infty)$, $n=2$ and $\alpha=\beta=s$ now yields ($i$).
		
		($ii$) The function $f_\varepsilon$ is continuous on $[0,\infty)$, non-constant, and operator monotone as the sum of the operator monotone functions $t$ and $-(t+\varepsilon)^{-1}$. Fix $r>1$. The entries of the matrix $\bigl[\Lambda_{f_\varepsilon,s,s}(y_i,y_j)\bigr]_{i,j=1}^2$ with $y_1=r$ and $y_2=r^{-1}$ depend continuously on $\varepsilon\ge0$, and for $\varepsilon=0$ they are those computed in the proof of ($i$). Since the determinant is negative for $\varepsilon=0$, it is negative for all sufficiently small $\varepsilon>0$, and Proposition \ref{prop:kernel} applies again.
		
		The final assertion is a reformulation of ($i$) and ($ii$).
	\end{proof}
	
	\begin{remark}\label{rem:range}
		The determinant \eqref{eq:det-sharp} makes sense for every $s>0$, and it vanishes identically at $s=1/2$, in accordance with Corollary \ref{cor:open-halfline}. For positive invertible $X$ and $Y$, the validity of \eqref{eq:s-family} for all $s>0$ is, by \eqref{eq:s-equiv} and Theorem \ref{thm:ando}, the chaotic order $\log X\le\log Y$. Hence the matrices in Corollary \ref{cor:sharp-s} satisfy the near order, by Corollary \ref{cor:open-halfline}, but not the chaotic order. In particular, the near order does not imply the chaotic order, even for $2\times2$ matrices, and $f(X)\le f(Y)$ does not imply the chaotic order in general. Thus, for positive invertible $X,Y$, the near order is implied by every relation $f(X)\le f(Y)$ with $f$ non-constant and operator monotone on $[0,\infty)$ or $(0,\infty)$, whereas for $0<s<1/2$ inequality \eqref{eq:s-family} need not hold. For $f(t)=t^{p}$ with $0<p\le1$, and for $f=\log$ on the open half-line, inequality \eqref{eq:s-family} holds for all $s>0$ by Theorems \ref{thm:furuta} and \ref{thm:ando}. The point of Theorem \ref{thm:monotone} is that no representation of $f$ enters.
	\end{remark}
	
	\begin{remark}\label{rem:bounded-domain}
		The assumption in Theorem \ref{thm:monotone} that $f$ is operator monotone on $[0,\infty)$ cannot, in general, be replaced by operator monotonicity on a bounded positive interval. Consider the function
		\[
		f(t)=\frac{1}{2-t}-\frac{1}{t-1},\qquad 1<t<2,
		\]
		which is operator monotone on $(1,2)$ as the sum of the operator monotone functions $-(t-2)^{-1}$ and $-(t-1)^{-1}$. Let $\alpha>0$ and $\beta\ge0$, and put $u=1+\varepsilon$ and $v=2-\varepsilon$ for $0<\varepsilon<1/2$. Since
		\[
		f'(t)=\frac{1}{(2-t)^{2}}+\frac{1}{(t-1)^{2}}\qquad\text{and}\qquad f(v)-f(u)=\frac{2}{\varepsilon}-\frac{2}{1-\varepsilon},
		\]
		we have $f'(u)=f'(v)\sim\varepsilon^{-2}$ and $f(v)-f(u)\sim2\varepsilon^{-1}$ as $\varepsilon\downarrow0$. Consequently, by \eqref{eq:kernel},
		\[
		\Lambda_{f,\alpha,\beta}(u,u)\sim\alpha\,\varepsilon^{2},\qquad
		\Lambda_{f,\alpha,\beta}(v,v)\sim\alpha\,2^{\alpha+\beta-1}\varepsilon^{2},\qquad
		\Lambda_{f,\alpha,\beta}(u,v)\sim\frac{2^{\beta}\bigl(2^{2\alpha}-1\bigr)}{2\bigl(1+2^{\alpha+\beta}\bigr)}\,\varepsilon .
		\]
		Hence the determinant of the matrix $\bigl[\Lambda_{f,\alpha,\beta}(y_i,y_j)\bigr]_{i,j=1}^2$ with $y_1=u$ and $y_2=v$ is negative for all sufficiently small $\varepsilon>0$. By Proposition \ref{prop:kernel} with $J=(1,2)$ and $n=2$, there are positive definite $X,Y\in M_2(\mathbb{C})$ with spectra in $(1,2)$ such that $f(X)\le f(Y)$ and $|X^{\alpha}Y^{\beta}|\not\le Y^{\alpha+\beta}$. Taking $\alpha=\beta=s$, we see that for every $s>0$ inequality \eqref{eq:s-family} fails for some such pair. In particular, the near order does not follow from $f(X)\le f(Y)$. The preceding counterexamples concern general positive definite pairs rather than pairs of the special form $(|T|,|\operatorname{Re}T|)$. For pairs of the form $(|T|,|\operatorname{Re}T|)$, the relation $f(|T|)\le f(|\operatorname{Re}T|)$ nevertheless forces $T=T^*$ for such functions, by Theorem \ref{thm:interval}.
	\end{remark}
	
	\begin{example}\label{ex:log1p}
		Let $f(t)=\log(1+t)$, an operator monotone function on $[0,\infty)$. Then $f(X)\le f(Y)$ does not imply $\log X\le\log Y$ for positive definite matrices. Consequently, it does not imply $X^{p}\le Y^{p}$ for any $p>0$ either, because $X^{p}\le Y^{p}$ implies $p\log X=\log X^{p}\le\log Y^{p}=p\log Y$ by the operator monotonicity of the logarithm. By the majorization criterion recalled in Section \ref{sec:prelim}, applied on the open interval $f((0,\infty))=(0,\infty)$, it suffices to show that the function $h(u)=\log f^{-1}(u)=\log(e^{u}-1)$ is not operator monotone on $(0,\infty)$. Suppose that it is. By L\"owner's theorem \cite[Chapter V]{Bhatia}, $h$ extends holomorphically to the upper half-plane and analytically across $(0,\infty)$. The derivative of this extension agrees near the positive real axis with $e^z/(e^z-1)$, and hence, by the identity theorem, throughout the upper half-plane with the points $2\pi i k$, $k\in\mathbb{N}$, removed. This is impossible, because $e^z/(e^z-1)$ has a non-removable simple pole at $2\pi i$, whereas the derivative of the holomorphic extension is holomorphic there. Hence $h$ is not operator monotone. Nevertheless, by Theorem \ref{thm:monotone}, $\log(1+X)\le\log(1+Y)$ implies $|X^{s}Y^{s}|\le Y^{2s}$ for all $s\ge1/2$, and in particular the near order.
	\end{example}
	
	The inequalities \eqref{eq:s-family} concern the products $X^{s}Y^{s}$ with equal exponents. For the application in Section \ref{sec:FT} the relevant instance is $s=1$, and it is natural to ask, for a given $f$, for which $\rho\ge0$ the condition $f(X)\le f(Y)$ implies the related inequality $|XY^{\rho}|\le Y^{1+\rho}$. For powers and for the logarithm the answer is provided by the Furuta inequality and by the chaotic Furuta inequality.
	
	\begin{proposition}\label{prop:reduction}
		Let $X,Y\in\mathfrak{B}(\mathcal{H})$ be positive.
		\begin{enumerate}[\rm($i$)]
			\item If $p>0$, $\rho\ge\max\{1-p,0\}$ and $X^p\le Y^p$, then $|XY^{\rho}|\le Y^{1+\rho}$.
			\item If $X$ and $Y$ are invertible, $\rho\ge1$ and $\log X\le\log Y$, then $|XY^{\rho}|\le Y^{1+\rho}$.
		\end{enumerate}
	\end{proposition}
	
	\begin{proof}
		($i$) Apply Theorem \ref{thm:furuta} to $Y^p\ge X^p$ with $\alpha=2/p$, $r=\rho/p$ and $\beta=2$. The condition $(1+2r)\beta\ge\alpha+2r$ reads
		\[
		2+\frac{4\rho}{p}\ge\frac{2}{p}+\frac{2\rho}{p},
		\]
		which is equivalent to $\rho\ge1-p$ and therefore holds. The left-hand side of the Furuta inequality is
		\[
		\bigl(Y^{\rho}X^{2}Y^{\rho}\bigr)^{1/2}
		=\bigl((XY^{\rho})^{*}(XY^{\rho})\bigr)^{1/2}=|XY^{\rho}|,
		\]
		and the right-hand side is $(Y^{p})^{(1+\rho)/p}=Y^{1+\rho}$.
		
		($ii$) The operators $X^2$ and $Y^2$ are positive and invertible, and $\log X^2=2\log X\le2\log Y=\log Y^2$. The last statement of Theorem \ref{thm:ando} with $p=1$ and $r=\rho$ gives
		\[
		(Y^{\rho}X^{2}Y^{\rho})^{\rho/(1+\rho)}\le Y^{2\rho}.
		\]
		Since $\rho\ge1$, the exponent $(1+\rho)/(2\rho)$ lies in $(0,1]$, and the L\"owner--Heinz theorem yields $(Y^{\rho}X^{2}Y^{\rho})^{1/2}\le Y^{1+\rho}$.
	\end{proof}
	
	The thresholds $\rho\ge1-p$ and $\rho\ge1$ in Proposition \ref{prop:reduction} are sharp. For powers this is a special case of Tanahashi's theorem on the best possibility of the Furuta inequality \cite{Tan}, and for the logarithm it is a special case of a theorem of Yanagida \cite[Theorem 2]{Yanagida}.
	
	\begin{corollary}\label{cor:sharp}
		Let $\rho\ge0$.
		\begin{enumerate}[\rm($i$)]
			\item Let $0<p<1$. The implication $X^p\le Y^p\Rightarrow|XY^{\rho}|\le Y^{1+\rho}$ holds for all positive $X,Y\in\mathfrak{B}(\mathcal{H})$, where $\dim \mathcal{H}\ge2$, if and only if $\rho\ge1-p$.
			\item The implication $\log X\le\log Y\Rightarrow|XY^{\rho}|\le Y^{1+\rho}$ holds for all positive invertible $X,Y\in\mathfrak{B}(\mathcal{H})$, where $\dim \mathcal{H}\ge2$, if and only if $\rho\ge1$.
		\end{enumerate}
	\end{corollary}
	
	\begin{proof}
		The implications hold for the stated $\rho$ by Proposition \ref{prop:reduction}. For the converse it suffices to find $2\times2$ counterexamples, since these embed into $\mathfrak{B}(\mathcal{H})$ as $X\oplus I$ and $Y\oplus I$ with respect to a decomposition of $\mathcal{H}$ into a two-dimensional subspace and its orthogonal complement.
		
		Let $\rho<1-p$ in ($i$). If $\rho=0$, the implication would say that $X^{p}\le Y^{p}$ implies $X\le Y$, which fails for some positive $2\times2$ matrices because $t\mapsto t^{1/p}$ is not matrix monotone of order two. Let $\rho>0$. Then the exponents $\alpha=2/p$, $r=\rho/p$ and $\beta=2$ violate the condition of Theorem \ref{thm:furuta}, since
		\[
		(1+2r)\beta=2+\frac{4\rho}{p}<\frac{2}{p}+\frac{2\rho}{p}=\alpha+2r .
		\]
		By Tanahashi's theorem \cite{Tan} there exist $2\times2$ matrices $A\ge B\ge0$ such that
		\[
		\bigl(A^{\rho/p}B^{2/p}A^{\rho/p}\bigr)^{1/2}\not\le A^{(1+\rho)/p}.
		\]
		The positive matrices $X=B^{1/p}$ and $Y=A^{1/p}$ then satisfy $X^{p}=B\le A=Y^{p}$ and
		\[
		|XY^{\rho}|=\bigl(Y^{\rho}X^{2}Y^{\rho}\bigr)^{1/2}=\bigl(A^{\rho/p}B^{2/p}A^{\rho/p}\bigr)^{1/2}\not\le A^{(1+\rho)/p}=Y^{1+\rho}.
		\]
		
		Let $\rho<1$ in ($ii$). If $\rho=0$, the implication would say that $\log X\le\log Y$ implies $X\le Y$, which fails for some positive definite $2\times2$ matrices because the exponential function is not matrix monotone of order two. Let $\rho>0$. Yanagida's theorem \cite[Theorem 2]{Yanagida} states that for $p,q,r>0$ with $rq<p+r$ there exist positive definite $2\times2$ matrices $A$ and $B$ with $\log A\ge\log B$ and
		\[
		\bigl(A^{r/2}B^{p}A^{r/2}\bigr)^{1/q}\not\le A^{(p+r)/q}.
		\]
		We apply it with $p=2$, $r=2\rho$ and $q=2$, for which $rq=4\rho<2+2\rho=p+r$. The matrices $X=B$ and $Y=A$ then satisfy $\log X\le\log Y$ and
		\[
		|XY^{\rho}|=\bigl(Y^{\rho}X^{2}Y^{\rho}\bigr)^{1/2}\not\le Y^{1+\rho}.
		\]
	\end{proof}
	
	\begin{corollary}\label{cor:universal-rho}
		Let $\rho\ge0$. The implication
		\[
		f(X)\le f(Y)\quad\Longrightarrow\quad |XY^\rho|\le Y^{1+\rho}
		\]
		holds for all positive operators $X,Y$ on every Hilbert space and every non-constant continuous operator monotone function $f$ on $[0,\infty)$ if and only if $\rho\ge1$. For $\rho<1$ it already fails for $f(t)=\log(1+t)$ and positive definite $2\times2$ matrices.
	\end{corollary}
	\begin{proof}
		For $\rho=1$ the assertion is Theorem \ref{thm:monotone} with $s=1$. Let $\rho>1$, put $L=|XY|$ and $r=(\rho-1)/2$. Then $L\le Y^2$ by the case $\rho=1$. Theorem \ref{thm:furuta}, applied to $Y^{2}\ge L\ge0$ with $\alpha=\beta=2$ and this $r$, for which the condition $(1+2r)\beta\ge\alpha+2r$ reduces to $r\ge0$, gives
		\[
		(Y^{\rho-1}L^2Y^{\rho-1})^{1/2}\le Y^{1+\rho}.
		\]
		Since $L^2=YX^2Y$, the left-hand side is $(Y^{\rho}X^{2}Y^{\rho})^{1/2}=|XY^\rho|$.
		
		For the converse, take $f(t)=\log(1+t)$ and use Proposition \ref{prop:kernel} with $J=(0,\infty)$, $n=2$, $\alpha=1$ and $\beta=\rho$. In this case the kernel \eqref{eq:kernel} reads
		\[
		\Lambda_{f,1,\rho}(u,v)=\frac{u^{\rho}v^{\rho}(u+v)}{u^{1+\rho}+v^{1+\rho}}\cdot\frac{u-v}{f(u)-f(v)}\quad(u\neq v),\qquad
		\Lambda_{f,1,\rho}(u,u)=\frac{u^{\rho}}{f'(u)} .
		\]
		Fix $v=1$ and let $u\to\infty$. Then
		\[
		\Lambda_{f,1,\rho}(u,1)\sim\frac{u}{\log u},\qquad
		\Lambda_{f,1,\rho}(u,u)=u^\rho(1+u),\qquad
		\Lambda_{f,1,\rho}(1,1)=2.
		\]
		Thus
		\[
		\frac{\Lambda_{f,1,\rho}(u,1)^2}{\Lambda_{f,1,\rho}(u,u)\,\Lambda_{f,1,\rho}(1,1)}
		\sim\frac{u^{1-\rho}}{2(\log u)^2}\longrightarrow\infty
		\]
		if $\rho<1$. The corresponding $2\times2$ kernel matrix is not positive semidefinite for sufficiently large $u$, contradicting Proposition \ref{prop:kernel}.
	\end{proof}
	
	\bigskip
	
	\section{Application: Fong--Tsui type theorems}\label{sec:FT}
	
	\bigskip
	
	We first establish a weighted version of the Fong--Tsui theorem. We then derive a near-order characterization of self-adjointness and characterize the Kubo--Ando means that can replace the geometric mean. Finally, we treat operator monotone functions on more general intervals.
	
	\subsection{Weighted inequalities}\label{subsec:weighted}
	
	The following lemma is the analytic core of \cite{AKM}. For $X=H_0$ it is \cite[Lemma 2.1]{AKM}. We need the version in which the commutator is taken with an operator commuting with $H_0$, so we include the short proof. It uses the integral representation of the solution of the Sylvester equation $H_0Z+ZH_0=U$, see \cite[Theorem 9.2]{BR}.
	
	\begin{lemma}\label{lem:sylvester}
		Let $H_0,X,V,F\in\mathfrak{B}(\mathcal{H})$ satisfy $H_0\ge\delta I$ for some $\delta>0$, $X=X^*$, $XH_0=H_0X$, $V=V^*$ and $F\ge0$. If
		\begin{equation}\label{eq:lemma-hyp}
			V^2+i[X,V]+H_0F+FH_0\le0,
		\end{equation}
		then $V=F=0$.
	\end{lemma}
	
	\begin{proof}
		For $U\in\mathfrak{B}(\mathcal{H})$ put
		\[
		\Phi(U)=\int_0^\infty e^{-tH_0}Ue^{-tH_0}\,dt .
		\]
		Since $\lVert e^{-tH_0}\rVert\le e^{-\delta t}$, the integral converges in norm, and $\Phi$ is a positive linear map. Differentiating $t\mapsto e^{-tH_0}Ue^{-tH_0}$ and integrating over $[0,\infty)$ gives
		\begin{equation}\label{eq:phi-props}
			\Phi(H_0U+UH_0)=U,\qquad H_0\Phi(U)+\Phi(U)H_0=U .
		\end{equation}
		Since $X$ commutes with $H_0$, it commutes with every $e^{-tH_0}$, hence $\Phi([X,U])=[X,\Phi(U)]$.
		
		Let $Z=\Phi(V)$. Then $Z$ is self-adjoint and $V=H_0Z+ZH_0$ by \eqref{eq:phi-props}. Expanding the square,
		\[
		V^2=H_0ZH_0Z+H_0Z^2H_0+ZH_0^2Z+ZH_0ZH_0,
		\]
		while
		\[
		[H_0,Z]^*[H_0,Z]=(ZH_0-H_0Z)(H_0Z-ZH_0)=ZH_0^2Z-ZH_0ZH_0-H_0ZH_0Z+H_0Z^2H_0 .
		\]
		Subtracting, we obtain
		\[
		V^2-[H_0,Z]^*[H_0,Z]=2H_0ZH_0Z+2ZH_0ZH_0=H_0(2ZH_0Z)+(2ZH_0Z)H_0 .
		\]
		Applying $\Phi$ and using \eqref{eq:phi-props} yields
		\[
		\Phi(V^2)=2ZH_0Z+\Phi\bigl([H_0,Z]^*[H_0,Z]\bigr)\ge2ZH_0Z\ge2\delta Z^2 .
		\]
		Applying the positive map $\Phi$ to \eqref{eq:lemma-hyp} and using \eqref{eq:phi-props} again, we get
		\begin{equation}\label{eq:after-phi}
			\Phi(V^2)+i[X,Z]+F\le0,
		\end{equation}
		and therefore
		\[
		2\delta Z^2+i[X,Z]\le\Phi(V^2)+i[X,Z]\le -F\le0 .
		\]
		
		Choose $\lambda\in\sigma(Z)$ with $|\lambda|=\lVert Z\rVert$. Since $Z$ is self-adjoint, $\lambda$ is real and there is a sequence $(x_n)_{n\ge1}$ of unit vectors with $\lVert(Z-\lambda I)x_n\rVert\to0$. Writing $r_n=(Z-\lambda I)x_n$ we have
		\[
		\langle Z^2x_n,x_n\rangle=\lVert Zx_n\rVert^2\longrightarrow\lambda^2
		\]
		and, since $\lambda$ is real and $X$ is self-adjoint,
		\[
		\langle i[X,Z]x_n,x_n\rangle=i\bigl(\langle Zx_n,Xx_n\rangle-\langle Xx_n,Zx_n\rangle\bigr)
		=i\bigl(\langle r_n,Xx_n\rangle-\langle Xx_n,r_n\rangle\bigr)\longrightarrow0 .
		\]
		Passing to the limit in $\langle(2\delta Z^2+i[X,Z])x_n,x_n\rangle\le0$ gives $2\delta\lambda^2\le0$, so $\lambda=0$ and $Z=0$. Consequently $V=H_0Z+ZH_0=0$, and \eqref{eq:after-phi} reduces to $F\le0$. Since $F\ge0$, we conclude $F=0$.
	\end{proof}
	
	\begin{theorem}\label{thm:weighted}
		Let $T\in\mathfrak{B}(\mathcal{H})$ and let $R\in\mathfrak{B}(\mathcal{H})$ be a positive operator commuting with $\operatorname{Re}T$. The following statements are equivalent.
		\begin{enumerate}[\rm($i$)]
			\item $|TR|\le|\operatorname{Re}T|\,R$.
			\item $|TR|=|\operatorname{Re}T|\,R$.
			\item $(\operatorname{Im}T)R=0$.
		\end{enumerate}
	\end{theorem}
	
	\begin{proof}
		Write $A=\operatorname{Re}T$, $B=\operatorname{Im}T$ and $D=|A|$, and let $P$ be the orthogonal projection onto $\overline{\operatorname{ran}}\,R$. Since $R$ commutes with $A$, it commutes with $D$, and $E=DR\ge0$. Let $C=B^2+i[A,B]$, so that $T^*T=D^2+C$. The implication ($ii$)$\Rightarrow$($i$) is trivial. If ($iii$) holds, then $TR=AR$, whence $|TR|=(RA^2R)^{1/2}=DR$, which is ($ii$).
		
		Suppose that ($i$) holds, and define $K=E-|TR|$, so that $0\le K\le E$. Comparing the identities $|TR|^2=E^2+RCR$ and $|TR|^2=(E-K)^2$ gives
		\begin{equation}\label{eq:identity}
			RCR+EK+KE=K^2.
		\end{equation}
		Assume that $k=\|K\|>0$ and choose $a$ with $k/2<a<k$. Then $K^2\le kK$. Let $\mathcal{M}=\mathbf{1}_{(a,\infty)}(E)\mathcal{H}$. Since $E$ commutes with $A$, $D$ and $R$, the subspace $\mathcal{M}$ reduces all three operators. If $\mathcal{M}=\{0\}$, then $E\le aI$ and $k\le a$, a contradiction. Write $X_0=X_{\mathcal{M}}$ for compressions to $\mathcal{M}$. We have
		\[
		E_0=D_0R_0\ge aI_{\mathcal{M}},\qquad E_0\le\|D\|R_0 .
		\]
		Here $\|D\|>0$, since otherwise $K=0$. Thus $R_0$ is invertible on $\mathcal{M}$. Compressing \eqref{eq:identity} and using $K^2\le kK$ yields
		\[
		R_0\bigl((B^2)_0+i[A_0,B_0]\bigr)R_0+E_0K_0+K_0E_0\le kK_0.
		\]
		Put $F=R_0^{-1}K_0R_0^{-1}\ge0$. Since $R_0$ commutes with $E_0$, congruence by $R_0^{-1}$ gives
		\[
		(B^2)_0+i[A_0,B_0]+E_0F+FE_0\le kF.
		\]
		By \eqref{eq:comp-square}, and with $H_0=E_0-(k/2)I_{\mathcal{M}}\ge(a-k/2)I_{\mathcal{M}}$, we obtain
		\[
		B_0^2+i[A_0,B_0]+H_0F+FH_0\le0.
		\]
		The operators $A_0$ and $H_0$ commute, so Lemma \ref{lem:sylvester} gives $F=0$. Hence $K_0=0$, and the positivity of $K$ implies $Kx=0$ for all $x\in \mathcal{M}$. If $\mathcal{N}=\mathcal{M}^\perp$, then $K=P_{\mathcal{N}}KP_{\mathcal{N}}$, and
		\[
		K\le P_{\mathcal{N}}EP_{\mathcal{N}}\le aP_{\mathcal{N}}\le aI.
		\]
		This contradicts $k>a$. Consequently $K=0$, and \eqref{eq:identity} becomes $RCR=0$.
		
		As $\operatorname{ran}R$ is dense in $P\mathcal{H}$, we have $PCP=0$. The subspace $P\mathcal{H}$ reduces $A$, because $A$ commutes with $R$. Writing $X_1=X_{P\mathcal{H}}$, we have
		\[
		(B^2)_1+i[A_1,B_1]=0,
		\qquad B_1^2+i[A_1,B_1]\le0,
		\]
		where the second relation follows from the first and \eqref{eq:comp-square}. If $P\mathcal{H}\ne\{0\}$, Lemma \ref{lem:sylvester} with $H_0=I_{P\mathcal{H}}$, $X=A_1$, $V=B_1$ and $F=0$ yields $B_1=0$. Thus $(B^2)_1=0$, and $\|Bx\|^2=\langle B^2x,x\rangle=0$ for $x\in P\mathcal{H}$. Therefore $BP=0$. The same conclusion is immediate if $P\mathcal{H}=\{0\}$. Finally, $BR=0$ is equivalent to $BP=0$ by density of $\operatorname{ran}R$ in $P\mathcal{H}$, which proves ($iii$).
	\end{proof}
	
	\begin{corollary}\label{thm:main}
		Let $T\in\mathfrak{B}(\mathcal{H})$ and $\rho\ge0$, with the convention $|\operatorname{Re}T|^0=I$. The following statements are equivalent.
		\begin{enumerate}[\rm($i$)]
			\item $\bigl|T|\operatorname{Re}T|^\rho\bigr|\le |\operatorname{Re}T|^{1+\rho}$.
			\item $\bigl|T|\operatorname{Re}T|^\rho\bigr|= |\operatorname{Re}T|^{1+\rho}$.
			\item $(\operatorname{Im}T)\,|\operatorname{Re}T|^{\rho}=0$.
		\end{enumerate}
	\end{corollary}
	\begin{proof}
		Apply Theorem \ref{thm:weighted} with $R=|\operatorname{Re}T|^\rho$, which is positive and commutes with $\operatorname{Re}T$.
	\end{proof}
	
	For $\rho=0$ this is the theorem of \cite{AKM}. For $\rho>0$, statement ($iii$) says that $\operatorname{Im}T$ vanishes on $\overline{\operatorname{ran}}\,|\operatorname{Re}T|^{\rho}=(\ker\operatorname{Re}T)^{\perp}$. Since $\operatorname{Im}T$ is self-adjoint, this means that $\ker(\operatorname{Re}T)$ reduces $T$ and that $T$ is self-adjoint on $(\ker\operatorname{Re}T)^{\perp}$.
	
	The hypothesis ($i$) of Corollary \ref{thm:main} depends only on the positive operators $|T|$ and $|\operatorname{Re}T|$. Indeed, for every $\rho\ge0$,
	\begin{equation}\label{eq:same-modulus}
		\bigl(|T|\,|\operatorname{Re}T|^{\rho}\bigr)^{*}\bigl(|T|\,|\operatorname{Re}T|^{\rho}\bigr)=|\operatorname{Re}T|^{\rho}\,T^*T\,|\operatorname{Re}T|^{\rho}=\bigl(T|\operatorname{Re}T|^{\rho}\bigr)^{*}\bigl(T|\operatorname{Re}T|^{\rho}\bigr),
	\end{equation}
	so that $\bigl|\,|T|\,|\operatorname{Re}T|^{\rho}\bigr|=\bigl|T|\operatorname{Re}T|^{\rho}\bigr|$.
	
	\begin{remark}\label{rem:sharp-main}
		For $\rho>0$ the hypothesis ($i$) of Corollary \ref{thm:main} carries no information on $\ker(\operatorname{Re}T)$, and its conclusion cannot be improved. If $\mathcal{H}=\mathcal{H}_1\oplus \mathcal{H}_2$ and $T=A_1\oplus iB_2$ with self-adjoint $A_1\in\mathfrak{B}(\mathcal{H}_1)$ and $B_2\in\mathfrak{B}(\mathcal{H}_2)$, then $\ker(\operatorname{Re}T)\supseteq \mathcal{H}_2$, statement ($ii$) holds, and $T\neq T^*$ whenever $B_2\neq0$. The additional condition $\ker(\operatorname{Re}T)\subseteq\ker T$ removes this obstruction, as in the near-order characterization below.
	\end{remark}
	
	\subsection{Near-order criteria for self-adjointness}\label{subsec:near}
	
	We first extend the near-order condition to non-invertible positive operators.
	
	\begin{proposition}\label{prop:singular-near}
		Let $X,Y$ be positive operators. The following are equivalent:
		\begin{enumerate}[\rm($i$)]
			\item $\ker Y\subseteq\ker X$ and $(Y^{1/2}XY^{1/2})^{1/2}\le Y$;
			\item there exists a positive contraction $W$ such that $X=WYW$ and $W$ vanishes on $\ker Y$.
		\end{enumerate}
		If either condition holds, then $|X^sY^s|\le Y^{2s}$ for all $s\ge1/2$.
	\end{proposition}
	\begin{proof}
		Let $P$ be the projection onto $(\ker Y)^\perp$ and $Z=(Y^{1/2}XY^{1/2})^{1/2}$. If ($i$) holds, the inequality $0\le Z\le Y$ implies the existence of a positive contraction $W$ supported on $P\mathcal{H}$ such that $Z=Y^{1/2}WY^{1/2}$. Indeed, on $\operatorname{ran}Y^{1/2}$ the positive sesquilinear form defined by
		\[
		q(Y^{1/2}u,Y^{1/2}v)=\langle Zu,v\rangle
		\]
		is well defined and bounded, since $\ker Y\subseteq\ker Z$ and the Cauchy--Schwarz inequality gives $|\langle Zu,v\rangle|\le\|Y^{1/2}u\|\,\|Y^{1/2}v\|$. Extend this form continuously to $P\mathcal{H}$ and use its representing operator, extended by zero on $\ker Y$. Squaring the identity for $Z$ gives $Y^{1/2}(X-WYW)Y^{1/2}=0$. By density of $\operatorname{ran}Y^{1/2}$ in $P\mathcal{H}$, we have $P(X-WYW)P=0$. Both $X$ and $WYW$ vanish on $\ker Y$ and are self-adjoint, hence $X=WYW$.
		
		Conversely, if ($ii$) holds, then $\ker Y\subseteq\ker X$ and $Y^{1/2}WY^{1/2}$ is the positive square root of $Y^{1/2}XY^{1/2}$. Since $W\le I$, this square root is bounded above by $Y$.
		
		To prove the last assertion, take $0<\varepsilon<1$ and put $W_\varepsilon=(1-\varepsilon)W+\varepsilon I$, $Y_\varepsilon=Y+\varepsilon I$, and $X_\varepsilon=W_\varepsilon Y_\varepsilon W_\varepsilon$. These operators are positive and invertible, $W_\varepsilon\le I$, and $X_\varepsilon\#Y_\varepsilon^{-1}=W_\varepsilon$. The Ando--Hiai inequality with exponent $2s\ge1$ yields $X_\varepsilon^{2s}\#Y_\varepsilon^{-2s}\le I$. Use \eqref{eq:s-equiv} and pass to the norm limit as $\varepsilon\downarrow0$.
	\end{proof}
	
	\begin{theorem}\label{thm:near}
		Let $T\in\mathfrak{B}(\mathcal{H})$. Then $T=T^*$ if and only if
		\begin{equation}\label{eq:near-hyp}
			\ker(\operatorname{Re}T)\subseteq\ker T\qquad\text{and}\qquad\bigl(|\operatorname{Re}T|^{1/2}\,|T|\,|\operatorname{Re}T|^{1/2}\bigr)^{1/2}\le|\operatorname{Re}T|.
		\end{equation}
		In particular, if $\operatorname{Re}T$ is injective, the kernel condition is automatic. If $\operatorname{Re}T$ is invertible, the second condition is precisely $|T|\#|\operatorname{Re}T|^{-1}\le I$.
	\end{theorem}
	\begin{proof}
		Write $D=|\operatorname{Re}T|$ and $B=\operatorname{Im}T$, and note that $\ker D=\ker(\operatorname{Re}T)$. If $T=T^*$, then $|T|=D$, so both conditions in \eqref{eq:near-hyp} hold. Conversely, assume \eqref{eq:near-hyp}. Proposition \ref{prop:singular-near}, applied with $X=|T|$ and $Y=D$ and using $\ker|T|=\ker T$, gives $\bigl|\,|T|D\bigr|\le D^2$, which is its last assertion with $s=1$. By \eqref{eq:same-modulus} with $\rho=1$, this means that $|TD|\le D^{2}$, and Corollary \ref{thm:main} yields $BD=0$. Hence $B$ vanishes on $\overline{\operatorname{ran}}\,D=(\ker D)^{\perp}$. It also vanishes on $\ker D$, because both $T$ and $\operatorname{Re}T$ vanish there. Hence $B=0$.
	\end{proof}
	
	We next characterize the Kubo--Ando means for which the near-order criterion of Theorem \ref{thm:near} remains valid. No symmetry assumption is needed.
	
	\begin{corollary}\label{cor:means}
		Let $\sigma$ be a Kubo--Ando mean with representing function $\phi$, and assume that $\mathcal{H}\neq\{0\}$. The following statements are equivalent.
		\begin{enumerate}[\rm($i$)]
			\item $\sigma\ge\#$, that is, $\phi(t)\ge\sqrt{t}$ for all $t\ge0$.
			\item Every $T\in\mathfrak{B}(\mathcal{H})$ such that $\operatorname{Re}T$ is invertible and $|T|\,\sigma\,|\operatorname{Re}T|^{-1}\le I$ is self-adjoint.
		\end{enumerate}
	\end{corollary}
	
	\begin{proof}
		($i$)$\Rightarrow$($ii$) Let $T$ be as in ($ii$). Since the correspondence $\sigma\mapsto\phi$ is an order isomorphism and the geometric mean is symmetric,
		\[
		|\operatorname{Re}T|^{-1}\#|T|=|T|\#|\operatorname{Re}T|^{-1}\le|T|\,\sigma\,|\operatorname{Re}T|^{-1}\le I.
		\]
		By \eqref{eq:gm-form} and \eqref{eq:near-equiv}, this is the second condition in \eqref{eq:near-hyp}. As $\operatorname{Re}T$ is invertible, the kernel condition in \eqref{eq:near-hyp} is automatic, and Theorem \ref{thm:near} gives $T=T^*$.
		
		($ii$)$\Rightarrow$($i$) Suppose that $\phi(t_0)<\sqrt{t_0}$ for some $t_0\ge0$. Then $t_0>0$, because $\phi(0)\ge0$. Since $\phi$ is concave and increasing with $\phi(0)\ge0$ and $\phi(1)=1$, we have $\phi(t_0)\ge\min\{1,t_0\}>0$. Put
		\[
		a=\frac{1}{\phi(t_0)},\qquad c=\frac{\phi(t_0)}{t_0},\qquad b=\bigl(a^{2}-c^{2}\bigr)^{1/2}.
		\]
		The inequality $\phi(t_0)^{2}<t_0$ is equivalent to $a>c$, so $b>0$. Let $T=(c+ib)I$. Then $\operatorname{Re}T=cI$ is invertible, $|T|=(c^2+b^2)^{1/2}I=aI$, and $T\neq T^*$. Since $a^{-1}c^{-1}=t_0$, the definition of the mean gives
		\[
		|T|\,\sigma\,|\operatorname{Re}T|^{-1}=(aI)\,\sigma\,(c^{-1}I)=a\,\phi\bigl(a^{-1}c^{-1}\bigr)I=a\,\phi(t_0)I=I,
		\]
		which contradicts ($ii$).
	\end{proof}
	
	Statement ($i$) of Corollary \ref{cor:means} holds, for instance, for the arithmetic mean, the logarithmic mean, the Heinz means and the power means with exponent in $[0,1]$. It fails for the harmonic mean and, more generally, for the power means with exponent in $[-1,0)$, whose representing functions satisfy $\phi(t)<\sqrt{t}$ for $t>0$ with $t\neq1$. It also fails for the weighted geometric means $\#_\alpha$ with $\alpha\neq1/2$, since $t^{\alpha}<\sqrt{t}$ for $t>1$ if $\alpha<1/2$, and for $0<t<1$ if $\alpha>1/2$. For these means the failure is also visible from the identity
	\[
	(cX)\#_\alpha(cY)^{-1}=c^{1-2\alpha}\,(X\#_\alpha Y^{-1}),
	\]
	valid for invertible $X,Y$ and $c>0$. It shows that among the weighted geometric means only $\#=\#_{1/2}$ yields a condition that is invariant under $T\mapsto cT$.
	
	For $\sigma\ge\#$ with $\sigma\neq\#$, the condition in ($ii$) of Corollary \ref{cor:means} is sufficient but not necessary for self-adjointness. Indeed, if $T$ is self-adjoint and $\operatorname{Re}T$ is invertible, then $|T|=|\operatorname{Re}T|$, and the definition of the mean gives
	\[
	|T|\,\sigma\,|\operatorname{Re}T|^{-1}=|\operatorname{Re}T|\,\phi\bigl(|\operatorname{Re}T|^{-2}\bigr).
	\]
	This operator is below $I$ for all such $T$ if and only if $\phi(t)\le\sqrt{t}$ for all $t>0$. Hence $\#$ is the only Kubo--Ando mean for which the inequality $|T|\,\sigma\,|\operatorname{Re}T|^{-1}\le I$ is equivalent to $T=T^*$ for all operators $T$ with invertible real part.
	
	\subsection{Operator monotone functions on general intervals}\label{subsec:interval}
	
	The near-order approach works directly for operator monotone functions on the positive half-line. For functions on bounded intervals, however, the implication from $f(X)\le f(Y)$ to the near order may fail for arbitrary positive pairs (Remark \ref{rem:bounded-domain}). To overcome this difficulty for pairs of the form $(|T|,|\operatorname{Re}T|)$, we use a M\"obius change of variables together with the following rigidity lemma, which extends Lemma \ref{lem:sylvester}.
	
	\begin{lemma}\label{lem:rigidity}
		Let $E,W,X,V\in\mathfrak{B}(\mathcal{H})$ satisfy $E\ge0$, $0\le W\le I$, $X=X^*$, $V=V^*$ and $XE=EX$. If
		\begin{equation}\label{eq:rigidity-hyp}
			V^2+i[X,V]\le WEW-E,
		\end{equation}
		then $V=0$ and $(I-W)E=0$.
	\end{lemma}
	
	\begin{proof}
		Put $K=I-W$, so that $0\le K\le I$ and $WEW-E=KEK-EK-KE$. Hence \eqref{eq:rigidity-hyp} reads
		\begin{equation}\label{eq:rigidity-K}
			V^2+i[X,V]+EK+KE\le KEK .
		\end{equation}
		Every subspace $\mathcal{N}$ that reduces $E$, $X$, $V$ and $K$ also reduces $W$, and the compressions $E_{\mathcal{N}}$, $W_{\mathcal{N}}$, $X_{\mathcal{N}}$ and $V_{\mathcal{N}}$ satisfy the hypotheses of the lemma on $\mathcal{N}$.
		
		We first show that if $e=\|E\|>0$, then $V$ and $K$ vanish on $\mathcal{M}=\mathbf{1}_{(3e/4,\infty)}(E)\mathcal{H}$. Since $K^2\le K$ and $E\le eI$, we have $KEK\le eK^2\le eK$, and \eqref{eq:rigidity-K} gives
		\begin{equation}\label{eq:rigidity-step}
			V^2+i[X,V]+\Bigl(E-\frac e2I\Bigr)K+K\Bigl(E-\frac e2I\Bigr)\le0 .
		\end{equation}
		The subspace $\mathcal{M}$ reduces $E$ and $X$, because $X$ commutes with $E$. Put $H_0=E_{\mathcal{M}}-\frac e2I_{\mathcal{M}}$. Then $H_0\ge\frac e4I_{\mathcal{M}}$, and $H_0$ commutes with $X_{\mathcal{M}}$. Compressing \eqref{eq:rigidity-step} to $\mathcal{M}$ and using \eqref{eq:comp-square}, we obtain
		\[
		V_{\mathcal{M}}^2+i[X_{\mathcal{M}},V_{\mathcal{M}}]+H_0K_{\mathcal{M}}+K_{\mathcal{M}}H_0\le0 .
		\]
		Lemma \ref{lem:sylvester} gives $V_{\mathcal{M}}=0$ and $K_{\mathcal{M}}=0$. Since $K\ge0$, the equality $K_{\mathcal{M}}=0$ implies that $K$ vanishes on $\mathcal{M}$. The compression of \eqref{eq:rigidity-step} to $\mathcal{M}$ now reduces to $(V^2)_{\mathcal{M}}\le0$. Hence $\|Vx\|^2=\langle V^2x,x\rangle\le0$ for $x\in \mathcal{M}$, and $V$ vanishes on $\mathcal{M}$.
		
		Put $c_n=(3/4)^n\|E\|$ for $n\ge0$. We show by induction that $V$ and $K$ vanish on $\mathbf{1}_{(c_n,\infty)}(E)\mathcal{H}$ for every $n\ge0$. For $n=0$ this is clear, because $\mathbf{1}_{(\|E\|,\infty)}(E)=0$. Suppose that the assertion holds for some $n\ge0$, and let $\mathcal{N}=\mathbf{1}_{[0,c_n]}(E)\mathcal{H}$. Since $V$ and $K$ are self-adjoint and vanish on $\mathcal{N}^{\perp}$, the subspace $\mathcal{N}$ reduces $E$, $X$, $V$ and $K$. If $E_{\mathcal{N}}=0$, then $\mathbf{1}_{(c_{n+1},c_n]}(E)=0$. Otherwise $0<\|E_{\mathcal{N}}\|\le c_n$, and the first part, applied on $\mathcal{N}$, shows that $V$ and $K$ vanish on
		\[
		\mathbf{1}_{(3\|E_{\mathcal{N}}\|/4,\infty)}(E_{\mathcal{N}})\mathcal{N}=\mathbf{1}_{(3\|E_{\mathcal{N}}\|/4,c_n]}(E)\mathcal{H} .
		\]
		This subspace contains $\mathbf{1}_{(c_{n+1},c_n]}(E)\mathcal{H}$, because $3\|E_{\mathcal{N}}\|/4\le3c_n/4=c_{n+1}$. In both cases, $V$ and $K$ vanish on $\mathbf{1}_{(c_{n+1},c_n]}(E)\mathcal{H}$, and together with the induction hypothesis this shows that they vanish on $\mathbf{1}_{(c_{n+1},\infty)}(E)\mathcal{H}$.
		
		Since $c_n\to0$, the projections $\mathbf{1}_{(c_n,\infty)}(E)$ converge strongly to $\mathbf{1}_{(0,\infty)}(E)$. Hence $V$ and $K$ vanish on $\mathbf{1}_{(0,\infty)}(E)\mathcal{H}=\overline{\operatorname{ran}}\,E$, so that $KE=0$, that is, $(I-W)E=0$. The subspace $\ker E$ reduces $E$, $X$, $V$ and $K$, and the compression of \eqref{eq:rigidity-K} to $\ker E$ reads $V_0^2+i[X_0,V_0]\le0$, where $X_0$ and $V_0$ denote the compressions of $X$ and $V$. If $\ker E\neq\{0\}$, Lemma \ref{lem:sylvester} with $H_0=I$ and $F=0$ gives $V_0=0$. Hence $V=0$.
	\end{proof}
	
	\begin{theorem}\label{thm:interval}
		Let $J\subseteq\mathbb{R}$ be an interval, let $f$ be a non-constant continuous operator monotone function on $J$, and let $T\in\mathfrak{B}(\mathcal{H})$ be such that $\sigma(|T|)\cup\sigma(|\operatorname{Re}T|)\subseteq J$ and $J$ contains a number larger than $\|T\|$. If $f(|T|)\le f(|\operatorname{Re}T|)$, then $T=T^*$.
	\end{theorem}
	
	\begin{proof}
		Write $A=\operatorname{Re}T$ and $B=\operatorname{Im}T$, and put $P=T^*T=|T|^2$ and $Q=A^2=|A|^2$. Then
		\begin{equation}\label{eq:PQ}
			P-Q=B^2+i[A,B].
		\end{equation}
		Let $m$ be the smallest element of $\sigma(|T|)\cup\sigma(|A|)$, choose $\beta\in J$ with $\beta>\|T\|$, and put $a=m^2$ and $b=\beta^2$. Since $\|A\|\le\|T\|$, we have $0\le a<b$, $[\sqrt a,\sqrt b]\subseteq J$ and $\sigma(P)\cup\sigma(Q)\subseteq[a,\|T\|^2]\subseteq[a,b)$. The function
		\[
		h(t)=\frac{t-a}{b-t},\qquad a\le t<b,
		\]
		is a continuous increasing bijection of $[a,b)$ onto $[0,\infty)$, and its inverse
		\[
		h^{-1}(u)=\frac{a+bu}{1+u}=b-\frac{b-a}{1+u},\qquad u\ge0,
		\]
		is operator monotone on $[0,\infty)$, since $u\mapsto-(1+u)^{-1}$ is. The values of $h^{-1}(u)^{1/2}$ lie in $[\sqrt a,\sqrt b)\subseteq J$. Hence the function
		\[
		g(u)=f\bigl(h^{-1}(u)^{1/2}\bigr),\qquad u\ge0,
		\]
		is continuous and operator monotone on $[0,\infty)$, as a composition of operator monotone functions. Since $f$ is strictly increasing on $J$, the function $g$ is strictly increasing, and in particular non-constant.
		
		Put $S=h(P)$ and $E=h(Q)$. These are positive operators with $P=h^{-1}(S)$ and $Q=h^{-1}(E)$, and therefore
		\[
		g(S)=f(P^{1/2})=f(|T|)\le f(|A|)=f(Q^{1/2})=g(E).
		\]
		Theorem \ref{thm:monotone} with $s=1/2$ gives $(E^{1/2}SE^{1/2})^{1/2}\le E$. Moreover, $\ker E\subseteq\ker S$. Indeed, for $x\in\ker E$ we have
		\[
		0\le\bigl\langle(g(S)-g(0)I)x,x\bigr\rangle\le\bigl\langle(g(E)-g(0)I)x,x\bigr\rangle=0,
		\]
		so that $x\in\ker(g(S)-g(0)I)=\ker S$, because $g$ is strictly increasing. By Proposition \ref{prop:singular-near} there is a positive contraction $W$ such that
		\begin{equation}\label{eq:SWEW}
			S=WEW .
		\end{equation}
		
		Since $h^{-1}(u)=b-(b-a)(1+u)^{-1}$, we have
		\[
		P=bI-(b-a)(I+S)^{-1},\qquad Q=bI-(b-a)(I+E)^{-1},
		\]
		and hence
		\[
		P-Q=(b-a)\bigl((I+E)^{-1}-(I+S)^{-1}\bigr).
		\]
		Put $R=I+E$ and $L=I+S$. Then $R\ge I$ and $L\ge I$, and $R$ commutes with $A$, because $E=h(A^2)$. Multiplying by $R$ from both sides, we obtain
		\[
		R(P-Q)R=(b-a)\bigl(RR^{-1}R-RL^{-1}R\bigr)=(b-a)\bigl(R-RL^{-1}R\bigr).
		\]
		Since
		\[
		RL^{-1}R-2R+L=(L-R)L^{-1}(L-R)\ge0,
		\]
		we have $R-RL^{-1}R\le L-R=S-E$, and \eqref{eq:SWEW} gives
		\begin{equation}\label{eq:RPQR}
			R(P-Q)R\le(b-a)(WEW-E).
		\end{equation}
		
		On the other hand, \eqref{eq:PQ} and the commutativity of $R$ and $A$ give
		\[
		R(P-Q)R=RB^2R+iR(AB-BA)R=RB^2R+i(ARBR-RBRA)=RB^2R+i[A,RBR].
		\]
		Moreover, $(RBR)^2=RBR^2BR\le\|R\|^2RB^2R$. Consider the self-adjoint operators
		\[
		V=\frac{1}{\|R\|\sqrt{b-a}}\,RBR,\qquad X=\frac{\|R\|}{\sqrt{b-a}}\,A .
		\]
		Then $X$ commutes with $E$, and by \eqref{eq:RPQR},
		\[
		V^2+i[X,V]\le\frac{RB^2R+i[A,RBR]}{b-a}=\frac{R(P-Q)R}{b-a}\le WEW-E .
		\]
		Lemma \ref{lem:rigidity} gives $V=0$, that is, $RBR=0$. Since $R$ is invertible, $B=0$, and therefore $T=T^*$.
	\end{proof}
	
	\begin{remark}\label{rem:interval}
		The assumption that $J$ contains a number larger than $\|T\|$ is used only to map $[a,b)$ onto $[0,\infty)$. It holds whenever $J$ is open, and also for $J=[0,\infty)$. The case in which $\|T\|$ is the right endpoint of $J$ and belongs to $J$ is not covered by this argument. For operator monotone functions on bounded intervals, Remark \ref{rem:bounded-domain} shows that $f(X)\le f(Y)$ need not imply the near order for arbitrary positive pairs. For the pair $(|T|,|\operatorname{Re}T|)$, Theorem \ref{thm:interval} shows that this relation nevertheless forces $|T|=|\operatorname{Re}T|$.
	\end{remark}
	
	\begin{corollary}\label{cor:monotone-FT}
		Let $T\in\mathfrak{B}(\mathcal{H})$ and let $f$ be a non-constant continuous operator monotone function on $[0,\infty)$, or on $(0,\infty)$ if $|T|$ and $\operatorname{Re}T$ are invertible. If $f(|T|)\le f(|\operatorname{Re}T|)$, then $T=T^*$.
	\end{corollary}
	\begin{proof}
		Apply Theorem \ref{thm:interval} with $J=[0,\infty)$ or $J=(0,\infty)$, respectively.
	\end{proof}
	
	Alternatively, both cases follow directly from Theorem \ref{thm:near}. On $[0,\infty)$, the kernel inclusion follows by applying the same argument as for $\ker E\subseteq\ker S$ in the proof of Theorem \ref{thm:interval}, and on $(0,\infty)$ it is automatic. The second condition in \eqref{eq:near-hyp} follows from Theorem \ref{thm:monotone} or Corollary \ref{cor:open-halfline}, respectively.
	
	\begin{corollary}\label{cor:power-log}
		Let $T\in\mathfrak{B}(\mathcal{H})$.
		\begin{enumerate}[\rm($i$)]
			\item If $|T|^p\le|\operatorname{Re}T|^p$ for some $p>0$, then $T=T^*$.
			\item If $|T|$ and $\operatorname{Re}T$ are invertible and $\log|T|\le\log|\operatorname{Re}T|$, then $T=T^*$.
		\end{enumerate}
	\end{corollary}
	
	\begin{proof}
		For ($i$) with $0<p\le1$, apply Corollary \ref{cor:monotone-FT} with $f(t)=t^p$. For $p>1$, the L\"owner--Heinz theorem gives $|T|\le|\operatorname{Re}T|$, so the case $p=1$ applies. For ($ii$), apply Corollary \ref{cor:monotone-FT} with $f=\log$ on $(0,\infty)$.
	\end{proof}
	
	For $p\ge1$, part ($i$) is a direct consequence of \cite{AKM}. For $0<p<1$, the hypothesis is strictly weaker than the Fong--Tsui condition as an inequality between positive operators, since $t\mapsto t^{1/p}$ is not operator monotone. The following corollary summarizes the situation.
	
	\begin{corollary}\label{cor:char}
		Let $T\in\mathfrak{B}(\mathcal{H})$ be such that $\operatorname{Re}T$ is invertible. The following statements are equivalent.
		\begin{enumerate}[\rm($i$)]
			\item $T=T^*$.
			\item $|T|\le|\operatorname{Re}T|$.
			\item $f(|T|)\le f(|\operatorname{Re}T|)$ for every non-constant operator monotone function $f$ on $[0,\infty)$.
			\item $f(|T|)\le f(|\operatorname{Re}T|)$ for some non-constant operator monotone function $f$ on $[0,\infty)$.
			\item $|T|$ is invertible and $\log|T|\le\log|\operatorname{Re}T|$.
			\item $|T|\preceq|\operatorname{Re}T|$.
		\end{enumerate}
		Without the invertibility of $\operatorname{Re}T$, statements ($i$) to ($iv$) remain equivalent.
	\end{corollary}
	
	\begin{proof}
		If ($i$) holds, then $|T|=|\operatorname{Re}T|$, giving ($ii$) and ($iii$), while ($v$) and ($vi$) follow when $\operatorname{Re}T$ is invertible. Clearly ($iii$) implies ($iv$), and ($ii$) implies ($iv$) with $f(t)=t$. By Corollary \ref{cor:monotone-FT}, ($iv$) implies ($i$) without any invertibility assumption. Finally, ($v$) implies ($i$) by Corollary \ref{cor:power-log}, and ($vi$) implies ($i$) by Theorem \ref{thm:near}.
	\end{proof}
	
	\begin{remark}\label{rem:hierarchy}
		For arbitrary positive invertible operators $X,Y$, the L\"owner order implies both the chaotic order and $f(X)\le f(Y)$ for every operator monotone function $f$. The chaotic order implies the near order by \eqref{eq:chain-intro}, and so does $f(X)\le f(Y)$ when $f$ is non-constant and operator monotone on $[0,\infty)$ or $(0,\infty)$ (Theorem \ref{thm:monotone} and Corollary \ref{cor:open-halfline}). However, $f(X)\le f(Y)$ need not imply the chaotic order (Example \ref{ex:log1p}), and neither the chaotic nor the near order implies the L\"owner order (Corollary \ref{cor:sharp} with $\rho=0$). Theorem \ref{thm:near} therefore gives a self-adjointness criterion directly in terms of the weaker near order. Theorem \ref{thm:interval}, on the other hand, covers functions on bounded intervals, for which the near order need not follow from $f(X)\le f(Y)$ (Remark \ref{rem:bounded-domain}).
	\end{remark}
	
	\bigskip
	
	\section{Finite dimensions and finite von Neumann algebras}\label{sec:findim}
	
	\bigskip
	
	For matrices, the condition $f(|T|)\le f(|\operatorname{Re}T|)$ implies self-adjointness for every strictly increasing $f$, not only for operator monotone ones. The argument uses the hypothesis only through the singular values of $T$ and $\operatorname{Re}T$, and we include it in order to make clear what is lost in infinite dimensions. For a Hermitian $X\in M_n(\mathbb{C})$ let $\lambda_1(X)\ge\dots\ge\lambda_n(X)$ denote its eigenvalues in decreasing order, and for $X\in M_n(\mathbb{C})$ let $s_j(X)=\lambda_j(|X|)$ be its singular values.
	
	\begin{theorem}\label{thm:findim}
		Let $J\subseteq\mathbb{R}$ be an interval, let $f\colon J\to\mathbb{R}$ be strictly increasing, and let $T\in M_n(\mathbb{C})$ be such that $\sigma(|T|)\cup\sigma(|\operatorname{Re}T|)\subseteq J$. If $f(|T|)\le f(|\operatorname{Re}T|)$, then $T=T^*$.
	\end{theorem}
	
	\begin{proof}
		Write $A=\operatorname{Re}T$ and $B=\operatorname{Im}T$. By Weyl's monotonicity principle \cite[Chapter III]{Bhatia}, the hypothesis gives $\lambda_j(f(|T|))\le\lambda_j(f(|A|))$ for $j=1,\dots,n$. Since $f$ is increasing, the eigenvalues of $f(|T|)$ in decreasing order are $f(s_1(T)),\dots,f(s_n(T))$, and likewise for $A$. Hence $f(s_j(T))\le f(s_j(A))$ for every $j$, and since $f$ is strictly increasing,
		\begin{equation}\label{eq:sv}
			s_j(T)\le s_j(A),\qquad j=1,\dots,n .
		\end{equation}
		Squaring the non-negative terms and summing gives
		\[
		\operatorname{tr}(T^*T)=\sum_{j=1}^n s_j(T)^2\le\sum_{j=1}^n s_j(A)^2=\operatorname{tr}(A^2).
		\]
		Since $T^*T=A^2+B^2+i[A,B]$ and the trace of a commutator vanishes, it follows that $\operatorname{tr}(B^2)\le0$. Since $B^2\ge0$, we obtain $\operatorname{tr}(B^2)=0$. As $B^2$ is positive semidefinite, $B^2=0$, and hence $B=0$.
	\end{proof}
	
	\begin{remark}\label{rem:findim}
		The proof uses the hypothesis only through \eqref{eq:sv}, that is, through the inequalities
		\[
		\dim\mathbf{1}_{(t,\infty)}(|T|)\mathbb{C}^n\le\dim\mathbf{1}_{(t,\infty)}(|\operatorname{Re}T|)\mathbb{C}^n\qquad(t\in\mathbb{R}).
		\]
		These inequalities follow from $f(|T|)\le f(|\operatorname{Re}T|)$ as well as from $|T|\le|\operatorname{Re}T|$. This is why every strictly increasing $f$ works in finite dimensions. In infinite-dimensional spaces, however, ordinary Hilbert space dimensions do not provide sufficient information. An operator inequality $X\le Y$ between positive operators on $\mathcal{H}$ still yields $\dim\mathbf{1}_{(t,\infty)}(X)\mathcal{H}\le\dim\mathbf{1}_{(t,\infty)}(Y)\mathcal{H}$ for all $t$. Indeed, by the quadratic-form inequality the restriction of $\mathbf{1}_{(t,\infty)}(Y)$ to $\mathbf{1}_{(t,\infty)}(X)\mathcal{H}$ is injective, and its polar decomposition gives an isometry of $\mathbf{1}_{(t,\infty)}(X)\mathcal{H}$ into $\mathbf{1}_{(t,\infty)}(Y)\mathcal{H}$. This information, however, does not suffice. For the bilateral shift $U$ on $\ell^2(\mathbb{Z})$ one has $|U|=I$, while $|\operatorname{Re}U|$ is unitarily equivalent to multiplication by $|\cos\theta|$ on $L^2(\mathbb{T})$. Hence $\mathbf{1}_{(t,\infty)}(|U|)\mathcal{H}$ and $\mathbf{1}_{(t,\infty)}(|\operatorname{Re}U|)\mathcal{H}$ are both infinite-dimensional for $t<1$ and both trivial for $t\ge1$. The dimension inequalities thus hold for every $t$, but $U$ is not self-adjoint. On $\mathfrak{B}(\mathcal{H})$ with $\dim \mathcal{H}=\infty$ there is no faithful normal finite trace, and the operator inequality has to be used in full, which is what Theorems \ref{thm:monotone} and \ref{thm:interval} and Corollary \ref{thm:main} do.
	\end{remark}
	
	If dimensions are replaced by the values of a faithful normal finite trace on spectral projections, the argument of Theorem \ref{thm:findim} survives. For $f(t)=t$, the following result is contained in the theorem of Fong and Tsui for finite von Neumann algebras \cite{FT}.
	
	\begin{proposition}\label{prop:finite-trace}
		Let $\mathcal{M}\subseteq\mathfrak{B}(\mathcal{H})$ be a von Neumann algebra with a faithful normal finite trace $\tau$, let $J\subseteq\mathbb{R}$ be an interval, and let $f\colon J\to\mathbb{R}$ be strictly increasing. If $T\in\mathcal{M}$ satisfies $\sigma(|T|)\cup\sigma(|\operatorname{Re}T|)\subseteq J$ and $f(|T|)\le f(|\operatorname{Re}T|)$, then $T=T^*$.
	\end{proposition}
	
	\begin{proof}
		Write $A=\operatorname{Re}T$, $B=\operatorname{Im}T$, $X=|T|$ and $Y=|A|$. Since $f$ is monotone, it is Borel measurable and bounded on the spectra of $X$ and $Y$. Thus $f(X)$ and $f(Y)$ are defined by the bounded Borel functional calculus and belong to $\mathcal{M}$. For $t\ge0$ put $P_t=\mathbf{1}_{(t,\infty)}(X)$ and $Q_t=\mathbf{1}_{(t,\infty)}(Y)$, which belong to $\mathcal{M}$. We claim that
		\begin{equation}\label{eq:trace-proj}
			\tau(P_t)\le\tau(Q_t)\qquad(t\ge0).
		\end{equation}
		If $t\notin J$, then $t$ lies either below or above the interval $J$, which contains the spectra of $X$ and $Y$. Hence $P_t=Q_t=I$ in the first case and $P_t=Q_t=0$ in the second. Let $t\in J$, and suppose that $x\in P_t\mathcal{H}\cap\ker Q_t$ is non-zero. Since $f$ is strictly increasing, $x$ lies in the spectral subspace of $f(X)$ for the interval $(f(t),\infty)$ and in the spectral subspace of $f(Y)$ for the interval $(-\infty,f(t)]$. Hence
		\[
		\langle f(X)x,x\rangle>f(t)\|x\|^2\ge\langle f(Y)x,x\rangle,
		\]
		which contradicts $f(X)\le f(Y)$. Thus $P_t\mathcal{H}\cap\ker Q_t=\{0\}$, so that $\ker(Q_tP_t)=\ker P_t$. Let $Q_tP_t=V|Q_tP_t|$ be the polar decomposition, with $V\in\mathcal{M}$. The initial projection $V^*V$ is the projection onto $(\ker Q_tP_t)^{\perp}=P_t\mathcal{H}$, that is, $V^*V=P_t$, and the final projection $VV^*$ is the projection onto $\overline{\operatorname{ran}}\,Q_tP_t\subseteq Q_t\mathcal{H}$. Therefore
		\[
		\tau(P_t)=\tau(V^*V)=\tau(VV^*)\le\tau(Q_t),
		\]
		which proves \eqref{eq:trace-proj}.
		
		Let $E_X$ and $E_Y$ denote the spectral measures of $X$ and $Y$, respectively. By normality of $\tau$, the set functions
		\[
		\mu_X(\Delta)=\tau(E_X(\Delta)),\qquad
		\mu_Y(\Delta)=\tau(E_Y(\Delta))
		\]
		are finite positive measures on the Borel sets of $\mathbb{R}$.
		Using the spectral theorem, the scalar identity
		\[
		\lambda^2=\int_0^\infty 2t\,\mathbf{1}_{(t,\infty)}(\lambda)\,dt
		\qquad(\lambda\ge0),
		\]
		and Tonelli's theorem, we obtain
		\[
		\tau(X^2)=\int_{\sigma(X)}\lambda^2\,d\mu_X(\lambda)
		=\int_0^\infty 2t\,\tau(P_t)\,dt,
		\]
		and similarly for $Y$. Hence \eqref{eq:trace-proj} gives
		\[
		\tau(X^2)=\int_0^\infty 2t\,\tau(P_t)\,dt\le\int_0^\infty 2t\,\tau(Q_t)\,dt=\tau(Y^2).
		\]
		As $X^2=T^*T=A^2+B^2+i[A,B]$, $Y^2=A^2$ and $\tau([A,B])=0$, we obtain $\tau(B^2)\le0$. Since $\tau$ is faithful and $B^2\ge0$, it follows that $B^2=0$, and hence $B=0$.
	\end{proof}
	
	\bigskip
	\section*{Declarations}
	\noindent{\bf{Funding}}\\
	This work has been supported by the Ministry of Science, Technological Development and Innovation of the Republic of Serbia [Grant Number: 451-03-34/2026-03/200102].
	
	\vspace{0.5cm}
	
	\noindent{\bf{Availability of data and materials}}\\
	\noindent No data were used to support this study.
	\vspace{0.5cm}\\
	\noindent{\bf{Competing interests}}\\
	\noindent The author declares that he has no competing interests.
	\vspace{0.5cm}\\
	\noindent{\bf{Declaration of generative AI and AI-assisted technologies in the manuscript preparation process}}\\
	\noindent During the preparation of this work, the author used Claude (Anthropic) and ChatGPT (OpenAI) to identify relevant references, to verify the mathematical arguments, to assist in the derivation and drafting of parts of the results, and for language editing and improvement of the exposition. The author reviewed, verified and edited all generated content and takes full responsibility for the content of the published article.

\end{document}